\documentclass[11pt,a4paper]{amsart}
\usepackage[T1]{fontenc}
\usepackage{lmodern}
\usepackage{amsmath,amssymb,amsthm}
\usepackage[margin=25mm]{geometry}
\usepackage{array,booktabs,longtable}
\usepackage{microtype}
\usepackage[hidelinks]{hyperref}
\numberwithin{equation}{section}
\newtheorem{theorem}{Theorem}[section]
\newtheorem{lemma}[theorem]{Lemma}
\newtheorem{proposition}[theorem]{Proposition}
\newtheorem{conjecture}[theorem]{Conjecture}
\newtheorem{claim}[theorem]{Claim}
\theoremstyle{definition}
\newtheorem{definition}[theorem]{Definition}
\newtheorem{remark}[theorem]{Remark}
\newtheorem{example}[theorem]{Example}
\newcommand{\N}{\mathbb N}
\newcommand{\Z}{\mathbb Z}
\renewcommand{\P}{\mathbb P}
\renewcommand{\O}{\mathcal O}
\newcommand{\cbar}{\bar c_+}
\newcommand{\nbar}{\bar n}
\newcommand{\tableclearance}[1]{\par\begingroup\dimen0=\pagegoal\advance\dimen0 by-\pagetotal\ifdim\dimen0<#1\endgroup\newpage\else\endgroup\fi}
\title[Effective non-vanishing for WCI of amplitude at most 3]{Effective non-vanishing for weighted complete intersections of amplitude at most 3}
\author{Puyang Yu}
\address{School of Mathematical Sciences, Xiamen University, Xiamen, 361005, China}
\email{ypy1997@xmu.edu.cn}

\begin{document}
\begin{abstract}
We describe quasi-smooth weighted complete intersections with small amplitude.
We then show that Kawamata's effective non-vanishing conjecture, also known as
the Ambro--Kawamata non-vanishing conjecture, holds for quasi-smooth weighted
complete intersections with small amplitude.
\end{abstract}
\maketitle

\section{Introduction}
In this paper, we are interested in the following Kawamata effective
non-vanishing conjecture, also known as the Ambro--Kawamata non-vanishing
conjecture.

\begin{conjecture}[\cite{1,2}]\label{conj:ak}
Let $(X,\Delta)$ be a projective klt pair, and let $H$ be a nef Cartier
divisor on $X$ such that $H-K_X-\Delta$ is ample. Then $|H|\ne\varnothing$.
\end{conjecture}

The hypothesis of this conjecture is natural in birational geometry, as it
appears in the Kawamata--Viehweg vanishing theorem and the base point free
theorem. Its conclusion is surprising, however, and there is not much
evidence supporting the conjecture.

Historically, Ambro \cite{1} raised this conjecture as a question, and
Kawamata proved the 2-dimensional case \cite{2} and formulated it as a
conjecture. Even the 3-dimensional case remains widely open; see
\cite{8,7,6} for some special cases. A very special case predicts that an
ample Cartier divisor on a smooth Fano manifold or a smooth Calabi--Yau
manifold has a non-trivial global section. This is already interesting and
highly non-trivial, but remains widely open; see \cite{9} for related
discussion. Chen Jiang \cite{25} confirmed the conjecture for all
hyperk\"ahler manifolds. Ajit \cite{26} recently reported four-dimensional counterexamples to the unrestricted prediction.

Many important examples come from weighted complete intersections in
weighted projective spaces; see, for example, \cite{4,10,11,13,12}.
Pizzato, Sano, and Tasin \cite{5} confirmed Conjecture~\ref{conj:ak} for weighted
complete intersections that are Fano or Calabi--Yau, or have codimension
one. Chen Jiang and the author \cite{14} extended the result to weighted
complete intersections of codimension 2. Passantino \cite{15}
established the result in codimension 3. Przyjalkowski \cite{Smooth2026} recently treated smooth well-formed weighted complete intersections in every codimension.

Amplitude is important in classifying quasi-smooth weighted complete
intersections; for example, the well-known lists of well-formed quasi-smooth
weighted complete intersections were compiled by Fletcher in \cite{4}.
In this paper, we focus on weighted complete intersections with small
amplitude.

\begin{theorem}\label{thm:main}
Let $X=X_{d_1,\ldots,d_c}\subset\P(a_0,\ldots,a_n)$ be a well-formed
quasi-smooth weighted complete intersection with amplitude
$\alpha\in\{1,2,3\}$ that is not a linear cone. Let $H$ be an ample
Cartier divisor such that $H-K_X$ is ample. Then $|H|\ne\varnothing$.
\end{theorem}

The proof starts by writing $H=\O_X(h)$. By adjunction, the ampleness of
$H-K_X$ gives $h>\alpha$. An expression $h=\sum_i m_i a_i$ with
nonnegative integers $m_i$ then gives a monomial section of $H$.
Section~2 records the divisibility conditions imposed by the Cartier
property of $H$ in the notion of an $h$-regular pair $(d;a)$. Dividing
entries by a prime and canceling equal degrees and weights simplifies
these pairs while keeping track of their amplitude and regularity.

For regular pairs with weights greater than $1$ and no degree equal to a
weight, the bound $\delta(d;a)\ge c$ reduces the small-amplitude analysis
to $\delta(d;a)=c,c+1,c+2$. Section~3 classifies these cases and uses
them to start an induction on $h$. The resulting classification either
gives a weight $a_i$ dividing $h$, so that $x_i^{h/a_i}$ gives a section,
or leaves a short list of exceptional pairs. In the exceptional cases
allowed by the geometric hypotheses, the weights are $2$ and $3$. Their
Frobenius number, introduced in Section~2, is $1$, so every $h>\alpha$
is a nonnegative integer combination of the weights in these cases.

The tables in Section~\ref{sec:lists} describe well-formed, quasi-smooth
canonical 3-fold weighted complete intersections with all weights greater
than $1$, excluding linear cones. They collect examples in amplitude $1$
and give complete lists in amplitudes $2$ and $3$. Section~\ref{sec:classification-proofs}
uses the published
hypersurface classification and proves bounds on the weights and degrees
in higher codimension using degree inequalities, volume estimates and
local quotient conditions. The bounds reduce the classification to a
finite calculation using the well-formedness and quasi-smoothness
criteria and the Reid--Tai inequalities. The complete lists also give
sharp upper bounds for the largest weight and degree.

For definitions and basic facts about weighted complete intersections
(WCIs for short) and weighted projective spaces, we refer to \cite{3,4,5}.

\section{Preliminaries and notation}
\subsection{Auxiliary results}
\begin{definition}
Given a sequence of positive integers $a_0,\ldots,a_n$ and a subset
$I\subset\{0,\ldots,n\}$, define
\[
 a_I:=\gcd(a_i:i\in I).
\]
Here we set $\gcd(\varnothing)=1$ by convention.
\end{definition}

Abusing notation, we often omit the curly brackets in $a_I$; for example,
we write $a_{0,1,2}$ instead of $a_{\{0,1,2\}}$.

We gather some useful facts below. Some are well known, and we omit their
proofs.

\begin{lemma}
In Definition~2.1, $\gcd(a_I,a_J)=a_{I\cup J}$ for subsets
$I,J\subset\{0,\ldots,n\}$.
\end{lemma}

\begin{lemma}
Let $a,b$ be positive integers. Then
\[
 \operatorname{lcm}(a,b)+\gcd(a,b)\ge a+b.
\]
Moreover, equality holds if and only if $\gcd(a,b)=\min\{a,b\}$.
\end{lemma}

\subsection{$h$-regular pairs}
\begin{definition}\label{def:hregular}
Let $c\in\N$ and $n\in\Z_{\ge-1}$ be integers. Given a pair of integer
sequences
\[
 (d;a)=(d_1,\ldots,d_c;a_0,\ldots,a_n)
 \in\N_+^c\times\N_+^{n+1},
\]
we say that $(d;a)$ is \emph{$h$-regular} for a positive integer $h$ if,
for every subset $I=\{i_1,\ldots,i_k\}\subset\{0,\ldots,n\}$ such that
$a_I=\gcd(a_i:i\in I)>1$, one of the following holds:
\begin{enumerate}
 \item[(i)] There are distinct integers $p_1,\ldots,p_k\in\{1,\ldots,c\}$
 such that $a_I\mid d_{p_1},\ldots,d_{p_k}$;
 \item[(ii)] $a_I\mid h$.
\end{enumerate}
If a pair is $h$-regular for $h=1$, we simply call it \emph{regular}.
\end{definition}

If $(d;a)$ is $h$-regular, it is also $h'$-regular for every multiple $h'$
of $h$.

\begin{remark}
For technical reasons, Definition~\ref{def:hregular} admits $c=0$ or
$n=-1$, namely pairs of the form $(d;\varnothing)$,
$(\varnothing;a)$, and $(\varnothing;\varnothing)$.
\end{remark}

\begin{remark}
We abbreviate
\[
 \bigl(\underbrace{d_1,\ldots,d_1}_{\alpha_1},\ldots,
 \underbrace{d_l,\ldots,d_l}_{\alpha_l};
 \underbrace{a_0,\ldots,a_0}_{\beta_0},\ldots,
 \underbrace{a_k,\ldots,a_k}_{\beta_k}\bigr)
\]
as $(d_1^{(\alpha_1)},\ldots,d_l^{(\alpha_l)};
a_0^{(\beta_0)},\ldots,a_k^{(\beta_k)})$.
\end{remark}

For convenience, set $\cbar=\{1,\ldots,c\}$ and
$\nbar=\{0,\ldots,n\}$. For a pair $(d;a)$ with
$d=(d_1,\ldots,d_c)\in\N_+^c$ and
$a=(a_0,\ldots,a_n)\in\N_+^{n+1}$, define
\[
 \delta(d;a):=\sum_{j=1}^c d_j-\sum_{i=0}^n a_i.
\]
By \cite[Proposition~3.6]{5}, a quasi-smooth well-formed weighted complete
intersection $X=X_{d_1,\ldots,d_c}\subset\P(a_0,\ldots,a_n)$ gives an
$r$-regular pair $(d;a)$, where $r$ is a positive integer such that
$\O_X(r)$ is Cartier and generates $\operatorname{Pic}X$. Its amplitude
is $\alpha=\delta(d;a)$ by definition, so
$\omega_X\simeq\O_X(\delta(d;a))$. We also call $\delta(d;a)$ the
\emph{amplitude} of the pair $(d;a)$.

Let $p$ be a prime. Set
\[
 I_p:=\{i\in\nbar:p\mid a_i\},\qquad
 J_p:=\{j\in\cbar:p\mid d_j\}.
\]
We consider 2 new pairs obtained from $(d;a)$:
\begin{enumerate}
 \item[(1)]
 $(d^p;a^p):=((d_j/p)_{j\in J_p},(d_j)_{j\in\cbar\setminus J_p};
 (a_i/p)_{i\in I_p},(a_i)_{i\in\nbar\setminus I_p})$;
 \item[(2)]
 $(d(p);a(p)):=((d_j)_{j\in J_p};(a_i)_{i\in I_p})$.
\end{enumerate}
Note that
\[
 \delta(d;a)=\delta(d^p;a^p)+\frac{p-1}{p}\delta(d(p);a(p)).
\]

We usually consider WCIs that are not linear cones, meaning that
$d_j\ne a_i$ for all $j\in\cbar$ and $i\in\nbar$. To cancel doubles
$(d_j,a_i)$ with $d_j=a_i$, we introduce the following definition.

\begin{definition}\label{def:cancel}
For a pair $(d;a)$, choose subsets
$J_{(d;a)}=\{j_1,\ldots,j_l\}\subset\cbar$ and
$I_{(d;a)}=\{i_1,\ldots,i_l\}\subset\nbar$, for some $l\in\N$, such that
$d_{j_k}=a_{i_k}$ for $k=1,\ldots,l$, and $d_j\ne a_i$ for all
$j\in\cbar\setminus J_{(d;a)}$ and
$i\in\nbar\setminus I_{(d;a)}$. The remaining pair is uniquely
determined up to permutation. Define
\[
 (\widetilde d;\widetilde a):=
 ((d_j)_{j\in\cbar\setminus J_{(d;a)}};
 (a_i)_{i\in\nbar\setminus I_{(d;a)}}).
\]
\end{definition}

The regularity of these new pairs is related to that of $(d;a)$.
Precisely, we have the following lemmas.

\begin{lemma}\label{lem:cancel}
The pair $(\widetilde d;\widetilde a)$ is $h$-regular if $(d;a)$ is
$h$-regular.
\end{lemma}

\begin{lemma}
Let $(d;a)$ be an $h$-regular pair and let $p$ be a prime not dividing
$h$. Then $(d^p;a^p)$ and $(d(p);a(p))$ are $h$-regular. Hence
$(d(p)/p;a(p)/p)$ is also $h$-regular.
\end{lemma}

\begin{lemma}\label{lem:divideh}
Let $(d;a)$ be an $h$-regular pair and let $p$ be a prime dividing $h$.
Then $(d^p;a^p)$ is $h/p$-regular and $(d(p);a(p))$ is $h$-regular.
Hence $(d(p)/p;a(p)/p)$ is $h/p$-regular.
\end{lemma}

The proofs are not difficult; details can be found in
\cite[Lemmas~4.4--4.6]{5}.

When dealing with $(d(p)/p;a(p)/p)$, some entries of $a(p)/p$ may become
one, unlike the hypothesis $a_i>1$ in \cite[Proposition~5.2]{5}. The
following lemma helps describe what happens to $(d(p)/p;a(p)/p)$.

\begin{lemma}\label{lem:two}
Let $(d;a)\in\N_+^c\times\N_+^{n+1}$ be a regular pair with $c\ge n+1$.
Assume $d_j\ne a_i$ for every $i,j$ and that the only prime that can
divide any $a_i$ is $2$. Then the following hold.
\begin{enumerate}
 \item[(1)] If a prime $p>2$ divides some $d_{j_0}$, then
 \begin{equation}\label{eq:odddegree}
  \delta(d;a)\ge c+(p-1)\ge c+2.
 \end{equation}
 \item[(2)] If the only prime that can divide any $d_j$ is $2$, then
 \begin{equation}\label{eq:twobound}
  \delta(d;a)\ge\min\{2c-n-1,c+n+1\}.
 \end{equation}
 Moreover:
 \begin{enumerate}
  \item[(a)] if $n+1\le c<2n+2$, equality holds if and only if
  $(d;a)=(2^{(c)};1^{(n+1)})$;
  \item[(b)] if $c=2n+2$, equality holds if and only if
  $(d;a)=(2^{(c)};1^{(n+1)})$ or
  $(d;a)=(4^{(n+1)},1^{(c-n-1)};2^{(n+1)})$;
  \item[(c)] if $c>2n+2$, equality holds if and only if
  $(d;a)=(4^{(n+1)},1^{(c-n-1)};2^{(n+1)})$.
 \end{enumerate}
\end{enumerate}
\end{lemma}

\begin{proof}
For (1), let $(d';a)$ be obtained from $(d;a)$ by replacing $d_{j_0}$
with $d_{j_0}/p$. For every subset $I\subset\nbar$,
$\gcd(p,a_I)=1$, so $(d';a)$ is also regular. The hypothesis $c\ge n+1$
ensures that the pair $(d'';a')$ obtained by multiplying every entry of
$(d';a)$ by an odd prime $q$ remains regular. Applying
\cite[Proposition~5.1]{5} to $(d'';a')$ gives
\[
 \delta(d';a)=\delta(d'';a')/q\ge c.
\]
Therefore,
\[
 \delta(d;a)=\delta(d';a)+(p-1)\frac{d_{j_0}}p
 \ge c+p-1\ge c+2.
\]

For (2), write
\[
 (d;a)=(2^{\alpha_1},\ldots,2^{\alpha_c};
 2^{\beta_0},\ldots,2^{\beta_n})
\]
for integers $0\le\alpha_1\le\cdots\le\alpha_c$ and
$0\le\beta_0\le\cdots\le\beta_n$. Regularity and the hypothesis
$d_j\ne a_i$ imply that there is a subset
$I=\{k_0,\ldots,k_n\}\subset\{1,\ldots,c\}$ such that
$\beta_i<\alpha_{k_i}$ for every $0\le i\le n$. Thus
$2^{\alpha_{k_i}}-2^{\beta_i}\ge2^{\beta_i}$, and consequently
\begin{equation}\label{eq:twosum}
 \begin{aligned}
 \delta(d;a)&\ge 2^{\alpha_1}+\cdots+2^{\alpha_{c-n-1}}
             +2^{\beta_0}+\cdots+2^{\beta_n}\\
 &\ge(c-n-1)2^{\alpha_1}+(n+1)2^{\beta_0}.
 \end{aligned}
\end{equation}
Since $\alpha_1\ne\beta_0$, we have
\[
 \delta(d;a)\ge(c-n-1)+2(n+1)=c+n+1
 \quad\text{if }\alpha_1<\beta_0,
\]
and
\[
 \delta(d;a)\ge2(c-n-1)+(n+1)=2c-n-1
 \quad\text{if }\alpha_1>\beta_0.
\]
This proves \eqref{eq:twobound}.

If equality holds, then
$\alpha_1=\cdots=\alpha_{c-n-1}$,
$\alpha_{c-n}=\cdots=\alpha_c$, and
$\beta_0=\cdots=\beta_n=\alpha_c-1$.
If $n+1\le c<2n+2$, then $\alpha_1>\beta_0$, with
$\alpha_1=1$ and $\beta_0=0$.
If $c>2n+2$, then $\alpha_1<\beta_0$, with
$\alpha_1=0$ and $\beta_0=1$.
If $c=2n+2$, both possibilities can occur: either
$\alpha_1=1$, $\beta_0=0$, or $\alpha_1=0$, $\beta_0=1$.
The converse is easy to check.
\end{proof}

\subsection{Frobenius number}
\begin{definition}
Let $a_0,\ldots,a_n$ be positive integers with
$\gcd(a_0,\ldots,a_n)=1$. There is a largest integer
$F=F(a_0,\ldots,a_n)$ for which there are no nonnegative integers
$x_0,\ldots,x_n$ satisfying
\[
 F=x_0a_0+\cdots+x_na_n.
\]
This $F$ is called the \emph{Frobenius number} of $a_0,\ldots,a_n$.

More generally, let $a_0,\ldots,a_n$ be positive integers and let $h$ be
a multiple of $\gcd(a_0,\ldots,a_n)$. There is a largest multiple
$F^h=F^h(a_0,\ldots,a_n)$ of $h$ for which there are no nonnegative
integers $x_0,\ldots,x_n$ satisfying
\[
 F^h=x_0a_0+\cdots+x_na_n.
\]
This $F^h$ is called the \emph{$h$-Frobenius number} of
$a_0,\ldots,a_n$.
\end{definition}

\section{Main results}
To prove Theorem~\ref{thm:main}, we need several propositions describing
regular pairs with small amplitude. The following lemma is useful for
this purpose.

\begin{lemma}\label{lem:oddprime}
Let $(d;a)\in\N_+^c\times\N_+^{n+1}$ be a regular pair.
Assume $a_i>1$, $\gcd(a_0,\ldots,a_n)=1$, and $d_j\ne a_i$ for every
$i,j$. Then there is a prime $p\ne2$ dividing some $a_i$ such that
\[
 \delta(d;a)\ge c+(p-3)s,
\]
where $s=|J_p|$.
\end{lemma}

\begin{proof}
Let
\[
\begin{aligned}
 m&:=\bigl|\{j\in\cbar:d_j/p=a_i
            \text{ for some }i\in\nbar\setminus I_p\}\bigr|,\\
 \bar m&:=\bigl|\{i\in\nbar:1<d_j=a_i/p
            \text{ for some }j\in\cbar\setminus J_p\}\bigr|,\\
 l&:=\bigl|\{i\in\nbar:a_i=p\}\bigr|,\qquad
 l_1:=\bigl|\{j\in\cbar:d_j=1\}\bigr|,\\
 s&:=\bigl|\{j\in\cbar:p\mid d_j\}\bigr|=|J_p|,\qquad
 t:=\bigl|\{i\in\nbar:p\mid a_i\}\bigr|=|I_p|.
\end{aligned}
\]
By definition, $m\le s$, and regularity gives $l+\bar m\le t\le s$.
Let $(\widetilde d^p;\widetilde a^p)$ be the regular pair obtained by
canceling all doubles $(d_j^p,a_i^p)$ with $d_j^p=a_i^p$.
Removing every $\widetilde a_i^p=1$ gives a new regular pair
$(\widehat d^p;\widehat a^p)\in
\N_+^{\widehat c}\times\N_+^{\widehat n+1}$ for some
$\widehat c\le c$ and $\widehat n\le n$.
Let $l':=\min\{l,l_1\}$. Then
\[
 \widehat c=c-m-\bar m-l',
\]
and
\[
 \begin{aligned}
 \delta(d^p;a^p)&=\delta(\widehat d^p;\widehat a^p)-(l-l')\\
 &\ge\widehat c-(l-l')=c-m-\bar m-l.
 \end{aligned}
\]
Applying \cite[Lemma~5.1]{5} to $(d(p);a(p))$ gives
\[
 \delta(d(p);a(p))\ge sp.
\]
Combining these inequalities, we obtain
\begin{equation}\label{eq:regularbound}
 \begin{aligned}
 \delta(d;a)&=\delta(d^p;a^p)+\frac{p-1}{p}\delta(d(p);a(p))\\
 &\ge c-m-\bar m-l+(p-1)s\\
 &\ge c+(p-3)s.
 \end{aligned}
\end{equation}
\end{proof}

\cite[Proposition~5.2]{5} characterizes regular pairs
$(d;a)=(d_1,\ldots,d_c;a_0,\ldots,a_n)$ of amplitude $c$ with
$\gcd(a_0,\ldots,a_n)=1$. Removing the latter assumption gives the
following lemma.

\begin{lemma}\label{lem:amplitudec}
Let $(d;a)\in\N_+^c\times\N_+^{n+1}$ be a regular pair with
$\delta(d;a)=c$. Assume $a_i>1$ and $d_j\ne a_i$ for every $i,j$.
Then $(d;a)=(6^{(s)},1^{(c-s)};2^{(s)},3^{(s)})$ for some integer $s$.
\end{lemma}

\begin{proof}
Let $g=\gcd(a_0,\ldots,a_n)$. We will show $g=1$, after which
\cite[Proposition~5.2]{5} implies the asserted form.
If $g>1$, choose a prime $p\mid g$. Set
$J_p=\{j\in\cbar:p\mid d_j\}$ and $t=|J_p|$. Since $a(p)=a$,
\[
\begin{aligned}
 \delta(d;a)&=\delta(d(p);a(p))+
                    \sum_{j\in\cbar\setminus J_p}d_j\\
 &\ge\delta(d(p);a(p))+c-t\\
 &\ge tp+c-t\\
 &\ge c+t,
\end{aligned}
\]
where the second inequality follows from \cite[Proposition~5.1]{5}.
Regularity gives $t\ge n+1$, hence $\delta(d;a)\ge c+n+1$,
contradicting $\delta(d;a)=c$.
\end{proof}

For regular pairs of amplitude $c+1$, we have the following proposition.

\begin{proposition}\label{prop:amplitudecplusone}
Let $(d;a)\in\N_+^c\times\N_+^{n+1}$ be a regular pair with
$\delta(d;a)=c+1$. Assume $a_i>1$ and $d_j\ne a_i$ for every $i,j$.
Then $(d;a)=(6^{(s)},4,1^{(c-s-1)};2^{(s+1)},3^{(s)})$ for some integer
$s$.
\end{proposition}

\begin{proof}
First suppose $g=\gcd(a_0,\ldots,a_n)>1$, and choose a prime $p\mid g$.
As in the proof of Lemma~\ref{lem:amplitudec},
\[
 c+1=\delta(d;a)\ge c+(p-1)(n+1).
\]
Thus $p=2$ and $n=0$. Regularity implies $a_0=2$, and the only
possible form is $(d;a)=(4,1^{(c-1)};2)$.

If $g=1$, there is a prime $p\ne2$ dividing some $a_i$.
Keep the notation from the proof of Lemma~\ref{lem:oddprime}.
The assumption $\delta(d;a)=c+1$ implies $p=3$ and
$\delta(d(p);a(p))=sp$, so the only primes that can divide any $a_i$
are $2$ and $3$. We claim the following.

\begin{claim}\label{claim:counts}
Under the assumptions of the case $g=1$, we have $m=s$ and
$l+\bar m=s$.
\end{claim}

\begin{proof}[Proof of the claim]
By \eqref{eq:regularbound} and $p=3$,
\[
 2s\ge l+m+\bar m\ge2s-1.
\]
If $m=s-1$, then $l+\bar m=s$. Thus, for every $i\in I_3$, the integer
$a_i/3$ is either equal to some $d_j$ not divisible by $3$, or equal to
$1$. Applying Lemma~\ref{lem:two} to $(d(3)/3;a(3)/3)$ gives $s=t$ and
\[
 (d(3)/3;a(3)/3)=(2^{(s)};1^{(s)}).
\]
Since $m=s-1$, an entry of $\widehat d^3$ equals $2$.
But \eqref{eq:regularbound} gives
$\delta(\widehat d^3;\widehat a^3)=\widehat c$, with
$\widehat a_i^3>1$ and $\widehat d_j^3\ne\widehat a_i^3$ for all
$1\le j\le\widehat c$ and $0\le i\le\widehat n$.
If $\widehat a^3=\varnothing$, every entry of $\widehat d^3$ is $1$, a
contradiction. If $\widehat a^3\ne\varnothing$,
Lemma~\ref{lem:amplitudec} implies that no entry of $\widehat d^3$ is
$2$, again a contradiction.

Similarly, if $l+\bar m=s-1$, then
$\delta(\widehat d^3;\widehat a^3)=\widehat c$,
$\widehat a^3\ne\varnothing$, and
$(\widehat d^3;\widehat a^3)=(6,1^{(\widehat c-1)};2,3)$.
However, $m=s$ implies that no $\widehat d_j^3$ is divisible by $3$, a
contradiction. Therefore $l+\bar m=s$.
\end{proof}

By Claim~\ref{claim:counts},
$\delta(\widehat d^3;\widehat a^3)=\widehat c+1$, and none of the
entries $\widehat d_j^3,\widehat a_i^3$ is divisible by $3$.
Also, as in the proof of the claim, $l+\bar m=s$ and
$\delta(d(3)/3;a(3)/3)=s$ imply
$(d(3)/3;a(3)/3)=(2^{(s)};1^{(s)})$.

If $\widehat n=-1$, then
$(\widehat d^3;\widehat a^3)=(2,1^{(\widehat c-1)};\varnothing)$.
But $m=s$ implies that some $a_i=2$. Thus the entry $2$ of
$\widehat d^3$ comes from $d(3)/3$, contradicting $m=s$.

If $\widehat n\ge0$, then
$2\mid\gcd(\widehat a_0^3,\ldots,\widehat a_{\widehat n}^3)$.
The discussion for $g>1$ gives
$(\widehat d^3;\widehat a^3)=(4,1^{(\widehat c-1)};2)$.
Hence $(d;a)=(6^{(s)},4,1^{(c-s-1)};2^{(s+1)},3^{(s)})$ for some
positive integer $s$.
Together with the case $g>1$, this proves the proposition.
\end{proof}

When the amplitude equals $c+2$, the possible forms are more complicated.

\begin{proposition}\label{prop:amplitudecplustwo}
Let $(d;a)\in\N_+^c\times\N_+^{n+1}$ be a regular pair with
$\delta(d;a)=c+2$. Assume $a_i>1$ and $d_j\ne a_i$ for every $i,j$.
Then $(d;a)$ has one of the following forms, for some integer $s$:
\begin{enumerate}
 \item[(1)] $(6^{(s)},10,1^{(c-s-1)};2^{(s+1)},3^{(s)},5)$;
 \item[(2)] $(6^{(s+1)},1^{(c-s-1)};2^{(s)},3^{(s+1)})$;
 \item[(3)] $(6^{(s)},4,4,1^{(c-s-2)};2^{(s+2)},3^{(s)})$;
\end{enumerate}
or the special form $(12,2,1^{(c-2)};4,6)$.
\end{proposition}

\begin{proof}
Let $g=\gcd(a_0,\ldots,a_n)$. If $g>1$, choose a prime $p\mid g$.
As in the proof of Lemma~\ref{lem:amplitudec},
\[
 c+2=\delta(d;a)\ge c+(p-1)(n+1).
\]
Thus $p=2$ or $3$. If $p=3$, then $n=0$. Regularity implies $a_0=3$,
and the possible form is $(d;a)=(6,1^{(c-1)};3)$.
If $p=2$, then $n\le1$.
If $n=0$, regularity gives $c+2\ge c-1+a_0$. Thus $a_0=2$ and some
$d_j=4$. The sum of the remaining $c-1$ degrees is then $c$, which is
impossible because $d_j\ne2$ for all $j$.
If $n=1$, there are $j_1,j_2\in\cbar$ such that
$(d_{j_1},d_{j_2};a_0,a_1)$ is regular. Since $\delta(d;a)=c+2$,
\[
 4\ge\delta(d_{j_1},d_{j_2};a_0,a_1)\ge2p=4,
\]
where the last inequality follows from \cite[Proposition~5.1]{5}.
Thus $(d;a)=(12,2,1^{(c-2)};4,6)$ or
$(4^{(2)},1^{(c-2)};2^{(2)})$.

If $g=1$, keep the notation of Lemma~\ref{lem:oddprime} and its proof.
Equation~\eqref{eq:regularbound} gives $p\le5$.

\smallskip\noindent\textbf{Case 1:} $p=5$.
We have $s=1$, $l+m+\bar m=2s=2$, and
$\delta(\widehat d^5;\widehat a^5)=\widehat c$.
Since $\delta(d(5);a(5))=5$, we have $(d(5);a(5))=(10;5)$.
Applying Lemma~\ref{lem:amplitudec} gives
$(d;a)=(10,6^{(s)},1^{(c-s-1)};2^{(s+1)},3^{(s)},5)$.

\smallskip\noindent\textbf{Case 2:} $p=3$.
Since $l+m+\bar m\le2s$,
\[
 s\le\delta(d(3)/3;a(3)/3)\le s+1.
\]
If $\delta(d(3)/3;a(3)/3)=s+1$, then
\[
 l+\bar m=t=s,\qquad m=s,\qquad
 \delta(\widehat d^3;\widehat a^3)=\widehat c.
\]
Thus no entry of $\widehat a^3$ is divisible by $3$.
Applying Lemma~\ref{lem:amplitudec} to
$(\widehat d^3;\widehat a^3)$ gives
$(\widehat d^3;\widehat a^3)=(1^{(\widehat c)};\varnothing)$.
Since $(d(3)/3;a(3)/3)$ is regular of amplitude $s+1$,
Lemma~\ref{lem:two} implies that the only prime that can divide any
entry of this pair is $2$. Write
\[
 (d(3)/3;a(3)/3)=
 (2^{\alpha_1},\ldots,2^{\alpha_s};2^{\beta_1},\ldots,2^{\beta_s})
\]
for integers $0\le\alpha_1\le\cdots\le\alpha_s$ and
$0\le\beta_1\le\cdots\le\beta_s$.
Regularity and $d_j\ne a_i$ give $\alpha_j\ge\beta_j+1$ for every
$j$, so
\[
 s+1\ge2^{\beta_1}+\cdots+2^{\beta_s}.
\]
Consequently $\beta_1=\cdots=\beta_{s-1}=0$ and $\beta_s\le1$.
If $\beta_s=0$, Lemma~\ref{lem:two} gives amplitude at least $s+2$,
a contradiction. If $\beta_s=1$, then $\alpha_1\ge2$.
The amplitude is therefore at least $3(s-1)+2=3s-1$, which forces
$s=1$. Then $(d;a)=(12,2,1^{(c-2)};4,6)$.

If $\delta(d(3)/3;a(3)/3)=s$, then
$2s-2\le m+\bar m+l\le2s$.
If any entry of $a(3)/3$ is not divisible by $3$,
Lemma~\ref{lem:two} implies
$(d(3)/3;a(3)/3)=(2^{(s)};1^{(s)})$, with $l=s$ and $\bar m=0$.
The only prime that can divide an entry of
$(\widehat d^3;\widehat a^3)$ is $2$, and
\[
 \delta(\widehat d^3;\widehat a^3)=\widehat c+2-(s-m).
\]
By \eqref{eq:twosum},
\[
\begin{aligned}
 \widehat c+2-(s-m)&=\delta(\widehat d^3;\widehat a^3)\\
 &\ge(\widehat c-\widehat n-1)+2(\widehat n+1)\\
 &=\widehat c+\widehat n+1.
\end{aligned}
\]
If $s-m=2$, then $\delta(\widehat d^3;\widehat a^3)=\widehat c$ and
$\widehat a^3=\varnothing$, so every entry of $\widehat d^3$ is $1$.
But $s-m=2$ implies that 2 entries of $\widehat d^3$ equal $2$, a
contradiction.

If $s-m=1$, then
$\delta(\widehat d^3;\widehat a^3)=\widehat c+1$ and
$\widehat n\le0$. An entry of $\widehat d^3$ equals $2$.
If $\widehat n=0$, then $\widehat a_0^3\ge4$ and
\[
 \delta(\widehat d^3;\widehat a^3)
 \ge2+(\widehat c-2)+\widehat a_0^3\ge\widehat c+4,
\]
a contradiction. If $\widehat n=-1$, then
$(\widehat d^3;\widehat a^3)=(2,1^{(\widehat c-1)};\varnothing)$.
Hence $(d;a)=(6^{(s)},1^{(c-s)};2^{(s-1)},3^{(s)})$.

If $s-m=0$, then
$\delta(\widehat d^3;\widehat a^3)=\widehat c+2$.
As in the case $g>1$,
$(\widehat d^3;\widehat a^3)=(4^{(2)},1^{(\widehat c-2)};2^{(2)})$.
Hence $(d;a)=(6^{(s)},4^{(2)},1^{(c-s-2)};2^{(s+2)},3^{(s)})$.

If there are $r\ge1$ entries of $a(3)/3$ divisible by $3$, regularity
of $(d(3)/3;a(3)/3)$ gives $l+\bar m\le s-r$ and $m\le s-r$.
Since $l+m+\bar m\ge2s-2$, we have $r=1$ and
$\delta(\widehat d^3;\widehat a^3)=\widehat c$.
Lemma~\ref{lem:amplitudec} gives
$(\widehat d^3;\widehat a^3)=(6,1^{(\widehat c-1)};2,3)$.
Since $m=s-1$, we can write
\[
 (d(3)/3;a(3)/3)=
 (6,2^{\alpha_1},\ldots,2^{\alpha_{s-1}};
  3,2^{\beta_1},\ldots,2^{\beta_{s-1}})
\]
for integers $1\le\alpha_1\le\cdots\le\alpha_{s-1}$ and
$0\le\beta_1\le\cdots\le\beta_{s-1}$.
Regularity ensures $\alpha_i\ge\beta_i+1$ for $2\le i\le s-1$.
The pair $(6,2^{\alpha_1};3,2^{\beta_1})$ is regular with amplitude at
least $4$. Thus $(d(3)/3;a(3)/3)$ cannot have amplitude $s$, a
contradiction.
\end{proof}

For general $h$-regular pairs of small amplitude, we have the following
propositions.

\begin{proposition}\label{prop:hampone}
Let $(d;a)\in\N_+^c\times\N_+^{n+1}$ be an $h$-regular pair with
$\delta(d;a)=1$, and $d_j\ne a_i$ for every $j\in\cbar$ and $i\in\nbar$.
Then one of the following holds:
\begin{enumerate}
 \item[(i)] some $a_i$ divides $h$;
 \item[(ii)] $(d;a)=(6;2,3)$.
\end{enumerate}
\end{proposition}

\begin{proof}
We argue by induction on $h$.
If $h=1$ and (i) fails, then $a_i\nmid h$ for all $i\in\nbar$, so
$a_i>1$. By \cite[Proposition~5.2]{5}, the amplitude of a regular pair
with all $a_i>1$ and $d_j\ne a_i$ for every $i,j$ is at least $c$.
Thus $c=1=\delta(d;a)$, and Lemma~\ref{lem:amplitudec} gives
$(d;a)=(6;2,3)$.

For $h>1$, suppose (i) fails. We show that $(d;a)=(6;2,3)$.
Since $1\mid h$, all $a_i>1$. There are 2 cases.

\smallskip\noindent\textbf{Case 1:} $\gcd(a_i,h)=1$ for all $i\in\nbar$.
Then $(d;a)$ is regular. Indeed, every subset $I\subset\nbar$ with
$a_I>1$ satisfies $\gcd(a_I,h)=1$, so Definition~\ref{def:hregular}
forces regularity. The case $h=1$ gives $(d;a)=(6;2,3)$.

\smallskip\noindent\textbf{Case 2:} $\gcd(a_{i_0},h)>1$ for some
$i_0\in\nbar$.
Choose a prime $p$ dividing both $h$ and $a_{i_0}$.
Since no $a_i$ divides $h$, $h$-regularity implies that $p$ divides
some $d_j$, so $J_p\ne\varnothing$.
Set $s=|J_p|\ge1$. Note that
\begin{equation}\label{eq:hdecomposition}
\begin{aligned}
 \delta(d;a)&=\delta(d^p;a^p)+\frac{p-1}{p}\delta(d(p);a(p))\\
 &=\delta(\widetilde d^p;\widetilde a^p)
      +(p-1)\delta(d(p)/p;a(p)/p),
\end{aligned}
\end{equation}
where $(\widetilde d^p;\widetilde a^p)\in
\N_+^{\widetilde c}\times\N_+^{\widetilde n+1}$ is obtained from
$(d^p;a^p)$ by canceling all doubles $(d_j^p,a_i^p)$ with
$d_j^p=a_i^p$.
Lemmas~\ref{lem:cancel} and \ref{lem:divideh} show that
$(\widetilde d^p;\widetilde a^p)$ and $(d(p)/p;a(p)/p)$ are both
$h/p$-regular. No entry of $\widetilde a^p$ or $a(p)/p$ divides $h/p$,
since some $a_i$ divides $p$ times that entry. For the same reason,
all these entries are greater than $1$.
Since $s\ge1$, \cite[Proposition~5.12]{5} gives
\[
 \delta(d(p)/p;a(p)/p)\ge1.
\]
The condition $\delta(d;a)=1$ forces
\[
 \delta(\widetilde d^p;\widetilde a^p)=0,\qquad p=2,\qquad
 \delta(d(p)/p;a(p)/p)=1.
\]
By induction, $(d(p)/p;a(p)/p)=(6;2,3)$.
The equality $\delta(\widetilde d^p;\widetilde a^p)=0$ implies
$\widetilde c=0$ and $\widetilde n=-1$.
Then some $d_j=2$, so an entry of $d(p)$ equals $1$, a contradiction.
Thus (i) holds in this case.
\end{proof}

\begin{proposition}\label{prop:hamptwo}
Let $(d;a)\in\N_+^c\times\N_+^{n+1}$ be an $h$-regular pair with
$\delta(d;a)=2$, and $d_j\ne a_i$ for every $j\in\cbar$ and $i\in\nbar$.
Then one of the following holds:
\begin{enumerate}
 \item[(i)] some $a_i$ divides $h$;
 \item[(ii)] $(d;a)$ has one of the following forms:
 \begin{enumerate}
  \item[(a)] $(6^{(s)},1^{(2-s)};2^{(s)},3^{(s)})$, for $s=1,2$;
  \item[(b)] $(12;4,6)$;
  \item[(c)] $(4;2)$.
 \end{enumerate}
\end{enumerate}
\end{proposition}

\begin{proof}
If (i) holds, we are done, so assume $a_i\nmid h$ for every $i$.
Since $1\mid h$, all $a_i>1$.
We argue by induction on $h$ to obtain either a contradiction or (ii).

If $h=1$, then $c\le\delta(d;a)=2$ by \cite[Proposition~5.2]{5}.
If $c=2$, Lemma~\ref{lem:amplitudec} gives
$(d;a)=(6,6;2,2,3,3)$ or $(6,1;2,3)$.
If $c=1$, Proposition~\ref{prop:amplitudecplusone} gives $(d;a)=(4;2)$.
Thus (ii) holds.

If $h>1$, there are 2 cases.

\smallskip\noindent\textbf{Case 1:} $\gcd(a_i,h)=1$ for all $i\in\nbar$.
Then $(d;a)$ is regular, reducing to the case $h=1$.

\smallskip\noindent\textbf{Case 2:} $\gcd(a_{i_0},h)>1$ for some
$i_0\in\nbar$.
Choose a prime $p$ dividing both $h$ and some $a_{i_0}$, with
$s=|J_p|\ge1$.
The amplitude of the $h/p$-regular pair $(d(p)/p;a(p)/p)$ is at least
$1$. Hence $p=2$ or $3$, since $p-1\le\delta(d;a)=2$.

If $p=3$, equation~\eqref{eq:hdecomposition} gives
$\delta(\widetilde d^3;\widetilde a^3)=0$ and
$\delta(d(3)/3;a(3)/3)=1$.
Thus $(\widetilde d^3;\widetilde a^3)=(\varnothing;\varnothing)$,
which implies that no entry of $(d(3)/3;a(3)/3)$ is divisible by $3$.
But Proposition~\ref{prop:hampone} gives
$(d(3)/3;a(3)/3)=(6;2,3)$, a contradiction.

If $p=2$, then $\widetilde a^2\ne\varnothing$.
Indeed, if $\widetilde a^2=\varnothing$, no entry of $a(2)/2$ is
divisible by $2$. But Proposition~\ref{prop:hampone} and induction
force an entry of $a(2)/2$ to be divisible by $2$, a contradiction.
It follows that
\[
 \delta(\widetilde d^2;\widetilde a^2)
 =\delta(d(2)/2;a(2)/2)=1.
\]
Applying Proposition~\ref{prop:hampone} gives
$(\widetilde d^2;\widetilde a^2)=(d(2)/2;a(2)/2)=(6;2,3)$.
Therefore $(d;a)=(12;4,6)$.
\end{proof}

\begin{proposition}\label{prop:hampthree}
Let $(d;a)\in\N_+^c\times\N_+^{n+1}$ be an $h$-regular pair with
$\delta(d;a)=3$, and $d_j\ne a_i$ for every $j\in\cbar$ and $i\in\nbar$.
Then one of the following holds:
\begin{enumerate}
 \item[(i)] some $a_i$ divides $h$;
 \item[(ii)] $(d;a)$ has one of the following forms:
 \begin{enumerate}
  \item[(a)] $(6^{(s)},1^{(3-s)};2^{(s)},3^{(s)})$, for $s=1,2,3$;
  \item[(b)] $(6^{(s)},4,1^{(1-s)};2^{(s+1)},3^{(s)})$, for $s=0,1$;
  \item[(c)] $(12,1;4,6)$;
  \item[(d)] $(10;2,5)$;
  \item[(e)] $(18;6,9)$;
  \item[(f)] $(6;3)$.
 \end{enumerate}
\end{enumerate}
\end{proposition}

\begin{proof}
Assume $a_i\nmid h$ for every $i$. Since $1\mid h$, all $a_i>1$.
We argue by induction on $h$ to obtain either a contradiction or (ii).

If $h=1$, then $c\le3=\delta(d;a)$ by \cite[Proposition~5.2]{5}.
If $c=3$, Lemma~\ref{lem:amplitudec} gives
$(6,1^{(2)};2,3)$, $(6^{(2)},1;2^{(2)},3^{(2)})$, or
$(6^{(3)};2^{(3)},3^{(3)})$.
If $c=2$, Proposition~\ref{prop:amplitudecplusone} gives
$(6,4;2^{(2)},3)$ or $(4,1;2)$.
If $c=1$, Proposition~\ref{prop:amplitudecplustwo} gives
$(10;2,5)$ or $(6;3)$.

If $h>1$, there are 2 cases.

\smallskip\noindent\textbf{Case 1:} $\gcd(a_i,h)=1$ for all $i\in\nbar$.
Then $(d;a)$ is regular, reducing to the case $h=1$.

\smallskip\noindent\textbf{Case 2:} $\gcd(a_{i_0},h)>1$ for some
$i_0\in\nbar$.
Choose a prime $p$ dividing both $h$ and some $a_{i_0}$, with
$s=|J_p|\ge1$.
The amplitude of the $h/p$-regular pair $(d(p)/p;a(p)/p)$ is at least
$1$. Hence $p=2$ or $3$, since $p-1\le\delta(d;a)=3$.

If $p=3$, then
\[
 \delta(\widetilde d^3;\widetilde a^3)
 =\delta(d(3)/3;a(3)/3)=1.
\]
Proposition~\ref{prop:hampone} gives
$(d(3)/3;a(3)/3)=(6;2,3)$.
Then $\widetilde a^3\ne\varnothing$, and
$(\widetilde d^3;\widetilde a^3)=(6;2,3)$ by the same proposition.
Hence $(d;a)=(18;6,9)$.

If $p=2$, then $\widetilde a^2\ne\varnothing$.
Indeed, otherwise no entry of $a(2)/2$ is divisible by $2$.
Propositions~\ref{prop:hampone} and \ref{prop:hamptwo} then imply that
the $h/2$-regular pair $(d(2)/2;a(2)/2)$ has amplitude $3$.
By induction, $(d(2)/2;a(2)/2)=(6;3)$, and $\widetilde d^2$ contains
exactly one $6$. But equation~\eqref{eq:hdecomposition} gives
$\delta(\widetilde d^2;\varnothing)=0$, a contradiction.
Therefore $\delta(\widetilde d^2;\widetilde a^2)\ge1$.

If $\delta(\widetilde d^2;\widetilde a^2)=1$, then
$(\widetilde d^2;\widetilde a^2)=(6;2,3)$ by
Proposition~\ref{prop:hampone}, and
$\delta(d(2)/2;a(2)/2)=2$.
The sequence $d(2)/2$ contains exactly one $6$, and $a(2)/2$ contains
exactly one $2$. Proposition~\ref{prop:hamptwo} gives
$(d(2)/2;a(2)/2)=(6,1;2,3)$.
This implies that $\widetilde d^2$ also contains a $1$, a contradiction.
If $\delta(\widetilde d^2;\widetilde a^2)=2$, then
$\delta(d(2)/2;a(2)/2)=1$.
For the same reason, $(d(2)/2;a(2)/2)=(6;2,3)$ and
$(\widetilde d^2;\widetilde a^2)=(6,1;2,3)$.
Thus $(d;a)=(12,1;4,6)$.
\end{proof}

Applying these propositions gives a proof of Theorem~\ref{thm:main}.

\begin{proof}[Proof of Theorem~\ref{thm:main}]
Write $H=\O_X(h)$ for some positive integer $h$.
Then $(d;a)=(d_1,\ldots,d_c;a_0,\ldots,a_n)$ is $h$-regular.
Since $X$ is well formed,
$\gcd(a_0,\ldots,\widehat a_i,\ldots,a_n)=1$ for every $i$, where
$\widehat a_i$ denotes omission of $a_i$.
Propositions~\ref{prop:hampone}--\ref{prop:hampthree} show that some
$a_i\mid h$, or $(d;a)=(6^{(2)};2^{(2)},3^{(2)})$, or
$(d;a)=(6^{(3)};2^{(3)},3^{(3)})$.
If $a_i\mid h$ for some $i$, then clearly $|H|\ne\varnothing$.
If $(d;a)=(6^{(2)};2^{(2)},3^{(2)})$, its Frobenius number is
$F(2,2,3,3)=1\le\delta(d;a)$, so $|H|\ne\varnothing$.
If $(d;a)=(6^{(3)};2^{(3)},3^{(3)})$, then
$F(2,2,2,3,3,3)=1\le\delta(d;a)$, so again $|H|\ne\varnothing$.
\end{proof}

\section{Lists of weighted complete intersections}
\label{sec:lists}
We consider 3-fold weighted complete intersections
\[
 X=X_{d_1,\ldots,d_c}\subset\mathbb P(a_0,\ldots,a_{c+3}),
 \qquad 2\le a_0\le\cdots\le a_{c+3},
\]
which are well formed, quasi-smooth, have canonical singularities, and are not linear cones. The degrees are arranged in nondecreasing order. The tables below collect the lists for amplitudes $1$, $2$ and $3$; their computational scope is specified for each amplitude.

We use the same notation in every table. The columns $\mathbf d$ and $\mathbf a$ give the multidegree and ambient weights, respectively. As in Remark~2.6, an entry $q^{(m)}$ means that $q$ is repeated $m$ times. The integer $h$ is the least positive integer for which $\mathcal O_X(h)$ is Cartier; the corresponding class generates the Cartier part of the grading. It is computed as the least common multiple of the stabilizer orders occurring on $X$. We write $\chi=\chi(\mathcal O_X)$ and use the canonical volume $K_X^3$ throughout.

Adjunction and weighted intersection theory give
\[
 \alpha=\sum_jd_j-\sum_i a_i,\qquad
 K_X\sim\mathcal O_X(\alpha),\qquad
 K_X^3=\alpha^3\frac{\prod_jd_j}{\prod_i a_i}.
\]
In all displayed entries $d_j>\alpha$ and every weight is greater than $1$. Thus the degree-$\alpha$ monomials are exactly the variables of weight $\alpha$, and the Cohen--Macaulay property and Serre duality yield
\[
 p_g(X)=\#\{i:a_i=\alpha\},\qquad
 \chi(\mathcal O_X)=1-p_g(X).
\]

For quotient germs we use
\[
 Q_r(b):=\frac1r(1,-1,b),\qquad
 P_r(u,v,w):=\frac1r(u,v,w).
\]
The parameter in $Q_r(b)$ is normalized by $1\le b\le r/2$, using the isomorphism $Q_r(b)\simeq Q_r(r-b)$. No coprimality condition is imposed: $Q_r(b)$ is terminal when $\gcd(r,b)=1$, and when $\gcd(r,b)>1$ it can be a special point of a singular curve. The notation $P_r(u,v,w)$ is used for quotient types not expressed as $Q_r(b)$; in particular $P_3(1,1,1)$ is canonical and nonterminal. A coefficient $m$ denotes $m$ points of the indicated type.

The symbol $C_r$ records a singular curve locus whose generic transverse quotient is $\frac1r(1,-1)$, equivalently a transverse $A_{r-1}$ singularity. It records the generic curve type, rather than a count of irreducible components. Special points of higher stabilizer order on such a locus are listed separately. Ordinary coordinate-stratum points with local type $\frac1r(0,1,-1)$ are already included in $C_r$ and are not counted again. All singularity entries are thereby expressed in one convention, including those originally written as $[r,b]$ or as explicit triples.

\subsection{Canonical WCIs with amplitude 1}
Iano-Fletcher~\cite{4} lists $23$ canonical 3-fold hypersurface families and $59$ codimension-2 families with amplitude $1$. Brown--Kasprzyk--Zhu~\cite{16} give further lists in higher codimension. Tables~\ref{tab:a1c1}--\ref{tab:a1c3} retain the entries whose ambient weights are all greater than $1$.

\begingroup
\fontsize{9}{11}\selectfont
\setlength{\tabcolsep}{3pt}
\renewcommand{\arraystretch}{1.15}
\tableclearance{176pt}
\begin{longtable}{@{}r >{\raggedright\arraybackslash}p{.14\textwidth} >{\raggedright\arraybackslash}p{.23\textwidth} r r r >{\raggedright\arraybackslash}p{.30\textwidth}@{}}
\caption{Canonical 3-fold WCIs with $\alpha=1$ and $c=1$ (6 entries).}\label{tab:a1c1}\\
\toprule
No. & Multidegree $\mathbf d$ & Weights $\mathbf a$ & $h$ & $K_X^3$ & $\chi$ & Singularities \\\midrule
\endfirsthead
\multicolumn{7}{c}{\tablename\ \thetable\ (continued from the previous page)}\\
\toprule
No. & Multidegree $\mathbf d$ & Weights $\mathbf a$ & $h$ & $K_X^3$ & $\chi$ & Singularities \\\midrule
\endhead
\midrule\multicolumn{7}{r}{\emph{Continued on the next page}}\\
\endfoot
\bottomrule
\endlastfoot
1 & $(18)$ & $(2,3^{(2)},4,5)$ & 60 & $1/20$ & 1 & $4Q_{2}(1)$; $6Q_{3}(1)$; $Q_{4}(1)$; $Q_{5}(2)$\\
2 & $(20)$ & $(2,3,4,5^{(2)})$ & 30 & $1/30$ & 1 & $5Q_{2}(1)$; $Q_{3}(1)$; $4Q_{5}(2)$\\
3 & $(28)$ & $(3,4,5,7,8)$ & 120 & $1/120$ & 1 & $Q_{3}(1)$; $3Q_{4}(1)$; $Q_{5}(2)$; $Q_{8}(3)$\\
4 & $(30)$ & $(2,3,4,5,15)$ & 60 & $1/60$ & 1 & $7Q_{2}(1)$; $2Q_{3}(1)$; $Q_{4}(1)$; $2Q_{5}(2)$\\
5 & $(40)$ & $(3,4,5,7,20)$ & 420 & $1/210$ & 1 & $Q_{3}(1)$; $2Q_{4}(1)$; $2Q_{5}(2)$; $Q_{7}(2)$\\
6 & $(46)$ & $(4,5,6,7,23)$ & 420 & $1/420$ & 1 & $3Q_{2}(1)$; $Q_{4}(1)$; $Q_{5}(2)$; $Q_{6}(1)$; $Q_{7}(3)$\\
\end{longtable}
\endgroup

\begingroup
\fontsize{9}{11}\selectfont
\setlength{\tabcolsep}{3pt}
\renewcommand{\arraystretch}{1.15}
\tableclearance{90pt}
\begin{longtable}{@{}r >{\raggedright\arraybackslash}p{.14\textwidth} >{\raggedright\arraybackslash}p{.23\textwidth} r r r >{\raggedright\arraybackslash}p{.30\textwidth}@{}}
\caption{Canonical 3-fold WCIs with $\alpha=1$ and $c=2$ (18 entries).}\label{tab:a1c2}\\
\toprule
No. & Multidegree $\mathbf d$ & Weights $\mathbf a$ & $h$ & $K_X^3$ & $\chi$ & Singularities \\\midrule
\endfirsthead
\multicolumn{7}{c}{\tablename\ \thetable\ (continued from the previous page)}\\
\toprule
No. & Multidegree $\mathbf d$ & Weights $\mathbf a$ & $h$ & $K_X^3$ & $\chi$ & Singularities \\\midrule
\endhead
\midrule\multicolumn{7}{r}{\emph{Continued on the next page}}\\
\endfoot
\bottomrule
\endlastfoot
1 & $(6,12)$ & $(2^{(2)},3^{(3)},4)$ & 6 & $1/6$ & 1 & $9Q_{2}(1)$; $8Q_{3}(1)$\\
2 & $(6,14)$ & $(2^{(3)},3^{(2)},7)$ & 6 & $1/6$ & 1 & $21Q_{2}(1)$; $2Q_{3}(1)$\\
3 & $(6,15)$ & $(2,3^{(3)},4,5)$ & 12 & $1/12$ & 1 & $Q_{2}(1)$; $10Q_{3}(1)$; $Q_{4}(1)$\\
4 & $(6,18)$ & $(2^{(2)},3^{(2)},4,9)$ & 12 & $1/12$ & 1 & $13Q_{2}(1)$; $4Q_{3}(1)$; $Q_{4}(1)$\\
5 & $(8,12)$ & $(2^{(2)},3^{(2)},4,5)$ & 30 & $2/15$ & 1 & $12Q_{2}(1)$; $4Q_{3}(1)$; $Q_{5}(2)$\\
6 & $(8,15)$ & $(2,3^{(2)},4,5^{(2)})$ & 30 & $1/15$ & 1 & $2Q_{2}(1)$; $5Q_{3}(1)$; $3Q_{5}(2)$\\
7 & $(8,22)$ & $(2,3,4^{(2)},5,11)$ & 60 & $1/30$ & 1 & $10Q_{2}(1)$; $Q_{3}(1)$; $2Q_{4}(1)$; $Q_{5}(1)$\\
8 & $(10,12)$ & $(2^{(2)},3,4,5^{(2)})$ & 10 & $1/10$ & 1 & $15Q_{2}(1)$; $2Q_{5}(2)$\\
9 & $(10,12)$ & $(2,3^{(2)},4^{(2)},5)$ & 12 & $1/12$ & 1 & $6Q_{2}(1)$; $4Q_{3}(1)$; $3Q_{4}(1)$\\
10 & $(10,14)$ & $(2^{(2)},3,4,5,7)$ & 12 & $1/12$ & 1 & $17Q_{2}(1)$; $Q_{3}(1)$; $Q_{4}(1)$\\
11 & $(10,18)$ & $(2,3,4,5,6,7)$ & 84 & $1/28$ & 1 & $7Q_{2}(1)$; $3Q_{3}(1)$; $Q_{4}(1)$; $Q_{7}(3)$\\
12 & $(10,21)$ & $(3,4,5^{(2)},6,7)$ & 60 & $1/60$ & 1 & $3Q_{3}(1)$; $Q_{4}(1)$; $2Q_{5}(2)$; $Q_{6}(1)$\\
13 & $(12,14)$ & $(2,3,4^{(2)},5,7)$ & 20 & $1/20$ & 1 & $9Q_{2}(1)$; $3Q_{4}(1)$; $Q_{5}(2)$\\
14 & $(12,16)$ & $(2,3,4,5,6,7)$ & 210 & $4/105$ & 1 & $8Q_{2}(1)$; $2Q_{3}(1)$; $Q_{5}(2)$; $Q_{7}(2)$\\
15 & $(12,18)$ & $(2,3,4,5,6,9)$ & 30 & $1/30$ & 1 & $9Q_{2}(1)$; $4Q_{3}(1)$; $Q_{5}(1)$\\
16 & $(12,18)$ & $(3,4^{(2)},5,6,7)$ & 140 & $3/140$ & 1 & $3Q_{2}(1)$; $3Q_{4}(1)$; $Q_{5}(1)$; $Q_{7}(2)$\\
17 & $(12,21)$ & $(3,4,5,6,7^{(2)})$ & 70 & $1/70$ & 1 & $Q_{2}(1)$; $Q_{5}(2)$; $3Q_{7}(2)$\\
18 & $(12,28)$ & $(3,4,5,6,7,14)$ & 210 & $1/105$ & 1 & $2Q_{2}(1)$; $2Q_{3}(1)$; $Q_{5}(1)$; $2Q_{7}(2)$\\
\end{longtable}
\endgroup

\begingroup
\fontsize{9}{11}\selectfont
\setlength{\tabcolsep}{3pt}
\renewcommand{\arraystretch}{1.15}
\tableclearance{90pt}
\begin{longtable}{@{}r >{\raggedright\arraybackslash}p{.14\textwidth} >{\raggedright\arraybackslash}p{.23\textwidth} r r r >{\raggedright\arraybackslash}p{.30\textwidth}@{}}
\caption{Canonical 3-fold WCIs with $\alpha=1$ and $c=3$ (13 entries).}\label{tab:a1c3}\\
\toprule
No. & Multidegree $\mathbf d$ & Weights $\mathbf a$ & $h$ & $K_X^3$ & $\chi$ & Singularities \\\midrule
\endfirsthead
\multicolumn{7}{c}{\tablename\ \thetable\ (continued from the previous page)}\\
\toprule
No. & Multidegree $\mathbf d$ & Weights $\mathbf a$ & $h$ & $K_X^3$ & $\chi$ & Singularities \\\midrule
\endhead
\midrule\multicolumn{7}{r}{\emph{Continued on the next page}}\\
\endfoot
\bottomrule
\endlastfoot
1 & $(6^{(3)})$ & $(2^{(4)},3^{(3)})$ & 2 & $1/2$ & 1 & $27Q_{2}(1)$\\
2 & $(6^{(2)},8)$ & $(2^{(3)},3^{(3)},4)$ & 6 & $1/3$ & 1 & $18Q_{2}(1)$; $4Q_{3}(1)$\\
3 & $(6^{(2)},10)$ & $(2^{(3)},3^{(2)},4,5)$ & 4 & $1/4$ & 1 & $22Q_{2}(1)$; $Q_{4}(1)$\\
4 & $(6,8,10)$ & $(2^{(2)},3^{(2)},4^{(2)},5)$ & 12 & $1/6$ & 1 & $14Q_{2}(1)$; $2Q_{3}(1)$; $2Q_{4}(1)$\\
5 & $(8,9,10)$ & $(2,3^{(2)},4^{(2)},5^{(2)})$ & 60 & $1/10$ & 1 & $4Q_{2}(1)$; $3Q_{3}(1)$; $2Q_{4}(1)$; $2Q_{5}(2)$\\
6 & $(8,10,12)$ & $(2,3,4^{(2)},5^{(2)},6)$ & 30 & $1/15$ & 1 & $10Q_{2}(1)$; $2Q_{3}(1)$; $2Q_{5}(1)$\\
7 & $(9,10,12)$ & $(2,3^{(2)},4,5,6,7)$ & 42 & $1/14$ & 1 & $5Q_{2}(1)$; $6Q_{3}(1)$; $Q_{7}(2)$\\
8 & $(10,11,12)$ & $(2,3,4,5^{(2)},6,7)$ & 210 & $11/210$ & 1 & $5Q_{2}(1)$; $2Q_{3}(1)$; $2Q_{5}(2)$; $Q_{7}(3)$\\
9 & $(10,12,14)$ & $(2,3,4,5,6,7,8)$ & 24 & $1/24$ & 1 & $8Q_{2}(1)$; $2Q_{3}(1)$; $Q_{4}(1)$; $Q_{8}(3)$\\
10 & $(10,12,18)$ & $(3,4,5^{(2)},6,7,9)$ & 105 & $2/105$ & 1 & $4Q_{3}(1)$; $2Q_{5}(1)$; $Q_{7}(3)$\\
11 & $(12,14,15)$ & $(3,4,5,6,7^{(2)},8)$ & 56 & $1/56$ & 1 & $Q_{2}(1)$; $Q_{4}(1)$; $2Q_{7}(2)$; $Q_{8}(3)$\\
12 & $(12,15,16)$ & $(3,4,5,6,7,8,9)$ & 126 & $1/63$ & 1 & $2Q_{2}(1)$; $3Q_{3}(1)$; $Q_{7}(2)$; $Q_{9}(2)$\\
13 & $(12,16,18)$ & $(4,5,6^{(2)},7,8,9)$ & 210 & $1/105$ & 1 & $6Q_{2}(1)$; $2Q_{3}(1)$; $Q_{5}(1)$; $Q_{7}(1)$\\
\end{longtable}
\endgroup

Chen--Chen--Chen~\cite{17} show that canonically embedded quasi-smooth 3-fold WCIs with codimension at least $4$ are $X_{2,2,2,3}\subset\mathbb P^7$ and $X_{2,2,2,2,2}\subset\mathbb P^8$. Their weights are all $1$, so neither appears in the present tables.

\subsection{Canonical WCIs with amplitude 2}
The following tables collect the amplitude-$2$ lists with weights greater than $1$. They include singular curve loci; the quotient notation above does not restrict the entries to isolated or terminal singularities.

\paragraph{Hypersurfaces.}
Brown--Kasprzyk~\cite[Section~3.2, Table~9]{18} classify $53$ well-formed quasi-smooth canonical 3-fold hypersurface families of amplitude $2$, allowing weights equal to $1$. Table~\ref{tab:a2c1} is the complete sublist of the $12$ families whose weights are all greater than $1$, arranged by increasing degree $d=d_1$. An exact enumeration using the well-formedness and monomial quasi-smoothness criteria and the Reid--Tai test recovers $53$ distinct canonical types; $41$ have a weight equal to $1$. Equality with the published total establishes completeness of the displayed sublist. The even-order $Q_r(b)$ entries mark special points on the locus $C_2$.

\begingroup
\fontsize{9}{11}\selectfont
\setlength{\tabcolsep}{3pt}
\renewcommand{\arraystretch}{1.15}
\tableclearance{90pt}
\begin{longtable}{@{}r >{\raggedright\arraybackslash}p{.14\textwidth} >{\raggedright\arraybackslash}p{.23\textwidth} r r r >{\raggedright\arraybackslash}p{.30\textwidth}@{}}
\caption{Canonical 3-fold hypersurfaces with $\alpha=2$ and weights greater than $1$ (12 entries).}\label{tab:a2c1}\\
\toprule
No. & Multidegree $\mathbf d$ & Weights $\mathbf a$ & $h$ & $K_X^3$ & $\chi$ & Singularities \\\midrule
\endfirsthead
\multicolumn{7}{c}{\tablename\ \thetable\ (continued from the previous page)}\\
\toprule
No. & Multidegree $\mathbf d$ & Weights $\mathbf a$ & $h$ & $K_X^3$ & $\chi$ & Singularities \\\midrule
\endhead
\midrule\multicolumn{7}{r}{\emph{Continued on the next page}}\\
\endfoot
\bottomrule
\endlastfoot
1 & $(20)$ & $(2,3,4^{(2)},5)$ & 12 & $1/3$ & 0 & $C_{2}$; $Q_{3}(1)$; $5Q_{4}(2)$\\
2 & $(24)$ & $(2,3,4,5,8)$ & 20 & $1/5$ & 0 & $C_{2}$; $3Q_{4}(2)$; $Q_{5}(1)$\\
3 & $(24)$ & $(3^{(2)},4,5,7)$ & 105 & $16/105$ & 1 & $8Q_{3}(1)$; $Q_{5}(1)$; $Q_{7}(3)$\\
4 & $(24)$ & $(3,4^{(2)},5,6)$ & 60 & $2/15$ & 1 & $C_{2}$; $4Q_{3}(1)$; $6Q_{4}(2)$; $Q_{5}(2)$\\
5 & $(26)$ & $(2^{(2)},3,4,13)$ & 12 & $1/3$ & -1 & $C_{2}$; $Q_{3}(1)$; $Q_{4}(2)$\\
6 & $(27)$ & $(3,4,5,6,7)$ & 420 & $3/35$ & 1 & $C_{2}$; $4Q_{3}(1)$; $Q_{4}(2)$; $Q_{5}(2)$; $Q_{6}(2)$; $Q_{7}(3)$\\
7 & $(30)$ & $(3,4,5,6,10)$ & 60 & $1/15$ & 1 & $C_{2}$; $5Q_{3}(1)$; $Q_{4}(2)$; $3Q_{5}(2)$\\
8 & $(32)$ & $(2,3,4,5,16)$ & 60 & $2/15$ & 0 & $C_{2}$; $Q_{3}(1)$; $2Q_{4}(2)$; $Q_{5}(2)$\\
9 & $(32)$ & $(4,5,6,7,8)$ & 420 & $4/105$ & 1 & $C_{2}$; $4Q_{4}(2)$; $Q_{5}(2)$; $Q_{6}(2)$; $Q_{7}(2)$\\
10 & $(44)$ & $(3,4,5,8,22)$ & 120 & $1/30$ & 1 & $C_{2}$; $Q_{3}(1)$; $5Q_{4}(2)$; $Q_{5}(1)$; $Q_{8}(2)$\\
11 & $(56)$ & $(5,6,7,8,28)$ & 420 & $1/105$ & 1 & $C_{2}$; $Q_{4}(2)$; $Q_{5}(1)$; $Q_{6}(2)$; $2Q_{7}(2)$\\
12 & $(66)$ & $(6,7,8,10,33)$ & 840 & $1/210$ & 1 & $C_{2}$; $Q_{3}(1)$; $Q_{7}(2)$; $Q_{8}(2)$; $Q_{10}(4)$\\
\end{longtable}
\endgroup

Proposition~\ref{prop:alpha2-c2-completeness} proves that the following 47 entries form the complete list under the stated hypotheses, without an experimental cutoff.

\begingroup
\fontsize{9}{11}\selectfont
\setlength{\tabcolsep}{3pt}
\renewcommand{\arraystretch}{1.15}
\tableclearance{90pt}
\begin{longtable}{@{}r >{\raggedright\arraybackslash}p{.14\textwidth} >{\raggedright\arraybackslash}p{.23\textwidth} r r r >{\raggedright\arraybackslash}p{.30\textwidth}@{}}
\caption{Canonical 3-fold WCIs with $\alpha=2$ and $c=2$ (47 entries).}\label{tab:a2c2}\\
\toprule
No. & Multidegree $\mathbf d$ & Weights $\mathbf a$ & $h$ & $K_X^3$ & $\chi$ & Singularities \\\midrule
\endfirsthead
\multicolumn{7}{c}{\tablename\ \thetable\ (continued from the previous page)}\\
\toprule
No. & Multidegree $\mathbf d$ & Weights $\mathbf a$ & $h$ & $K_X^3$ & $\chi$ & Singularities \\\midrule
\endhead
\midrule\multicolumn{7}{r}{\emph{Continued on the next page}}\\
\endfoot
\bottomrule
\endlastfoot
1 & $(6,12)$ & $(2^{(3)},3^{(2)},4)$ & 2 & $2$ & -2 & $C_{2}$\\
2 & $(6,14)$ & $(2^{(4)},3,7)$ & 2 & $2$ & -3 & $C_{2}$\\
3 & $(6,15)$ & $(2^{(2)},3^{(2)},4,5)$ & 4 & $1$ & -1 & $C_{2}$; $Q_{4}(2)$\\
4 & $(6,18)$ & $(2^{(3)},3,4,9)$ & 4 & $1$ & -2 & $C_{2}$; $Q_{4}(2)$\\
5 & $(6,20)$ & $(2^{(2)},3^{(2)},4,10)$ & 6 & $2/3$ & -1 & $C_{2}$; $2Q_{3}(1)$\\
6 & $(8,12)$ & $(2^{(2)},3^{(2)},4^{(2)})$ & 6 & $4/3$ & -1 & $C_{2}$; $4Q_{3}(1)$\\
7 & $(8,14)$ & $(2^{(3)},3,4,7)$ & 6 & $4/3$ & -2 & $C_{2}$; $Q_{3}(1)$\\
8 & $(8,15)$ & $(2,3^{(2)},4^{(2)},5)$ & 12 & $2/3$ & 0 & $C_{2}$; $5Q_{3}(1)$; $2Q_{4}(2)$\\
9 & $(8,18)$ & $(2^{(2)},3,4^{(2)},9)$ & 12 & $2/3$ & -1 & $C_{2}$; $2Q_{3}(1)$; $2Q_{4}(2)$\\
10 & $(9,12)$ & $(2^{(2)},3^{(2)},4,5)$ & 10 & $6/5$ & -1 & $C_{2}$; $Q_{5}(1)$\\
11 & $(9,15)$ & $(2,3^{(2)},4,5^{(2)})$ & 20 & $3/5$ & 0 & $C_{2}$; $Q_{4}(2)$; $3Q_{5}(1)$\\
12 & $(9,20)$ & $(2,3^{(2)},4,5,10)$ & 30 & $2/5$ & 0 & $C_{2}$; $3Q_{3}(1)$; $2Q_{5}(1)$\\
13 & $(9,20)$ & $(2,3,4,5,6,7)$ & 42 & $2/7$ & 0 & $C_{2}$; $Q_{3}(1)$; $Q_{6}(2)$; $Q_{7}(3)$\\
14 & $(10^{(2)})$ & $(2^{(4)},5^{(2)})$ & 2 & $2$ & -3 & $C_{2}$\\
15 & $(10,12)$ & $(2^{(2)},3,4^{(2)},5)$ & 4 & $1$ & -1 & $C_{2}$; $3Q_{4}(2)$\\
16 & $(10,14)$ & $(2^{(3)},4,5,7)$ & 4 & $1$ & -2 & $C_{2}$; $Q_{4}(2)$\\
17 & $(11,24)$ & $(3,4,5,6,7,8)$ & 420 & $11/105$ & 1 & $C_{2}$; $4Q_{3}(1)$; $3Q_{4}(2)$; $Q_{5}(1)$; $Q_{7}(2)$\\
18 & $(12^{(2)})$ & $(2^{(2)},3,4,5,6)$ & 10 & $4/5$ & -1 & $C_{2}$; $Q_{5}(2)$\\
19 & $(12^{(2)})$ & $(2,3^{(2)},4^{(2)},6)$ & 6 & $2/3$ & 0 & $C_{2}$; $8Q_{3}(1)$\\
20 & $(12,14)$ & $(2^{(2)},3,4,6,7)$ & 6 & $2/3$ & -1 & $C_{2}$; $2Q_{3}(1)$\\
21 & $(12,14)$ & $(2,3^{(2)},4,5,7)$ & 15 & $8/15$ & 0 & $4Q_{3}(1)$; $Q_{5}(1)$\\
22 & $(12,14)$ & $(2,3,4^{(2)},5,6)$ & 60 & $7/15$ & 0 & $C_{2}$; $2Q_{3}(1)$; $3Q_{4}(2)$; $Q_{5}(2)$\\
23 & $(12,15)$ & $(2,3,4,5^{(2)},6)$ & 10 & $2/5$ & 0 & $C_{2}$; $3Q_{5}(2)$\\
24 & $(12,15)$ & $(3^{(2)},4^{(2)},5,6)$ & 12 & $1/3$ & 1 & $C_{2}$; $10Q_{3}(1)$; $3Q_{4}(2)$\\
25 & $(12,18)$ & $(2,3,4^{(2)},6,9)$ & 12 & $1/3$ & 0 & $C_{2}$; $4Q_{3}(1)$; $3Q_{4}(2)$\\
26 & $(12,18)$ & $(2,3,4,5,6,8)$ & 40 & $3/10$ & 0 & $C_{2}$; $Q_{4}(2)$; $Q_{5}(2)$; $Q_{8}(2)$\\
27 & $(12,20)$ & $(2,3,4,5,6,10)$ & 30 & $4/15$ & 0 & $C_{2}$; $2Q_{3}(1)$; $2Q_{5}(2)$\\
28 & $(12,20)$ & $(3,4^{(2)},5,6,8)$ & 24 & $1/6$ & 1 & $C_{2}$; $2Q_{3}(1)$; $7Q_{4}(2)$; $Q_{8}(2)$\\
29 & $(12,20)$ & $(3,4,5^{(2)},6,7)$ & 105 & $16/105$ & 1 & $2Q_{3}(1)$; $4Q_{5}(2)$; $Q_{7}(3)$\\
30 & $(12,21)$ & $(3,4,5,6^{(2)},7)$ & 30 & $2/15$ & 1 & $C_{2}$; $6Q_{3}(1)$; $Q_{5}(2)$; $2Q_{6}(2)$\\
31 & $(12,26)$ & $(2,3,4,6,8,13)$ & 24 & $1/6$ & 0 & $C_{2}$; $2Q_{3}(1)$; $Q_{4}(2)$; $Q_{8}(2)$\\
32 & $(12,26)$ & $(2,4,5,6^{(2)},13)$ & 30 & $2/15$ & 0 & $C_{2}$; $Q_{5}(2)$; $2Q_{6}(2)$\\
33 & $(12,30)$ & $(2,3,4,6,10,15)$ & 30 & $2/15$ & 0 & $C_{2}$; $4Q_{3}(1)$; $Q_{5}(2)$\\
34 & $(14,15)$ & $(2,3,4,5,6,7)$ & 12 & $1/3$ & 0 & $C_{2}$; $2Q_{3}(1)$; $Q_{4}(2)$; $Q_{6}(2)$\\
35 & $(14,18)$ & $(2^{(2)},4,6,7,9)$ & 12 & $1/3$ & -1 & $C_{2}$; $Q_{3}(1)$; $Q_{4}(2)$\\
36 & $(15,16)$ & $(2,3,4,5,7,8)$ & 28 & $2/7$ & 0 & $C_{2}$; $2Q_{4}(2)$; $Q_{7}(3)$\\
37 & $(15,20)$ & $(3,4,5,6,7,8)$ & 168 & $5/42$ & 1 & $C_{2}$; $2Q_{3}(1)$; $2Q_{4}(2)$; $Q_{6}(2)$; $Q_{7}(3)$; $Q_{8}(2)$\\
38 & $(15,21)$ & $(3,4,5,6,7,9)$ & 36 & $1/9$ & 1 & $C_{2}$; $5Q_{3}(1)$; $Q_{4}(2)$; $Q_{6}(2)$; $Q_{9}(4)$\\
39 & $(15,24)$ & $(2,3,5,7,8,12)$ & 28 & $1/7$ & 0 & $C_{2}$; $Q_{4}(2)$; $Q_{7}(1)$\\
40 & $(15,24)$ & $(3,4,5,7,8,10)$ & 140 & $3/35$ & 1 & $C_{2}$; $3Q_{4}(2)$; $Q_{5}(1)$; $Q_{7}(3)$; $Q_{10}(4)$\\
41 & $(15,24)$ & $(3,5,6,7,8^{(2)})$ & 56 & $1/14$ & 1 & $C_{2}$; $Q_{7}(2)$; $3Q_{8}(2)$\\
42 & $(15,28)$ & $(3,4,5,7,8,14)$ & 56 & $1/14$ & 1 & $C_{2}$; $3Q_{4}(2)$; $2Q_{7}(3)$; $Q_{8}(2)$\\
43 & $(18,20)$ & $(3,4,5,6,8,10)$ & 120 & $1/10$ & 1 & $C_{2}$; $3Q_{3}(1)$; $2Q_{4}(2)$; $2Q_{5}(2)$; $Q_{8}(2)$\\
44 & $(18,35)$ & $(5,6,7,9,11,13)$ & 429 & $8/429$ & 1 & $Q_{3}(1)$; $Q_{11}(4)$; $Q_{13}(4)$\\
45 & $(20,24)$ & $(3,4,5,8,10,12)$ & 60 & $1/15$ & 1 & $C_{2}$; $2Q_{3}(1)$; $5Q_{4}(2)$; $2Q_{5}(1)$\\
46 & $(24,30)$ & $(6,7,8,9,10,12)$ & 252 & $1/63$ & 1 & $C_{2}$; $3Q_{3}(1)$; $Q_{4}(2)$; $Q_{7}(2)$; $Q_{9}(2)$\\
47 & $(24,50)$ & $(3,8,10,12,14,25)$ & 420 & $1/105$ & 1 & $C_{2}$; $2Q_{3}(1)$; $Q_{4}(2)$; $Q_{5}(1)$; $Q_{14}(4)$\\
\end{longtable}
\endgroup

Proposition~\ref{prop:alpha2-c3-completeness} proves that the following 23 entries form the complete list under the stated hypotheses, without an experimental cutoff.

\begingroup
\fontsize{9}{11}\selectfont
\setlength{\tabcolsep}{3pt}
\renewcommand{\arraystretch}{1.15}
\tableclearance{90pt}
\begin{longtable}{@{}r >{\raggedright\arraybackslash}p{.14\textwidth} >{\raggedright\arraybackslash}p{.23\textwidth} r r r >{\raggedright\arraybackslash}p{.30\textwidth}@{}}
\caption{Canonical 3-fold WCIs with $\alpha=2$ and $c=3$ (23 entries).}\label{tab:a2c3}\\
\toprule
No. & Multidegree $\mathbf d$ & Weights $\mathbf a$ & $h$ & $K_X^3$ & $\chi$ & Singularities \\\midrule
\endfirsthead
\multicolumn{7}{c}{\tablename\ \thetable\ (continued from the previous page)}\\
\toprule
No. & Multidegree $\mathbf d$ & Weights $\mathbf a$ & $h$ & $K_X^3$ & $\chi$ & Singularities \\\midrule
\endhead
\midrule\multicolumn{7}{r}{\emph{Continued on the next page}}\\
\endfoot
\bottomrule
\endlastfoot
1 & $(4,6,10)$ & $(2^{(5)},3,5)$ & 2 & $4$ & -4 & $C_{2}$\\
2 & $(6^{(3)})$ & $(2^{(5)},3^{(2)})$ & 2 & $6$ & -4 & $C_{2}$\\
3 & $(6^{(2)},8)$ & $(2^{(4)},3^{(2)},4)$ & 2 & $4$ & -3 & $C_{2}$\\
4 & $(6^{(2)},10)$ & $(2^{(4)},3,4,5)$ & 4 & $3$ & -3 & $C_{2}$; $Q_{4}(2)$\\
5 & $(6,8^{(2)})$ & $(2^{(3)},3^{(2)},4^{(2)})$ & 6 & $8/3$ & -2 & $C_{2}$; $2Q_{3}(1)$\\
6 & $(6,8,10)$ & $(2^{(3)},3,4^{(2)},5)$ & 4 & $2$ & -2 & $C_{2}$; $2Q_{4}(2)$\\
7 & $(8^{(2)},10)$ & $(2^{(2)},3,4^{(3)},5)$ & 12 & $4/3$ & -1 & $C_{2}$; $Q_{3}(1)$; $4Q_{4}(2)$\\
8 & $(8,9,12)$ & $(2,3^{(2)},4^{(2)},5,6)$ & 30 & $4/5$ & 0 & $C_{2}$; $6Q_{3}(1)$; $Q_{5}(2)$\\
9 & $(8,10,12)$ & $(2,3,4^{(3)},5,6)$ & 12 & $2/3$ & 0 & $C_{2}$; $2Q_{3}(1)$; $6Q_{4}(2)$\\
10 & $(8,10,14)$ & $(2^{(2)},4^{(2)},5,6,7)$ & 12 & $2/3$ & -1 & $C_{2}$; $2Q_{4}(2)$; $Q_{6}(2)$\\
11 & $(9,10,12)$ & $(2,3^{(2)},4,5^{(2)},7)$ & 35 & $24/35$ & 0 & $2Q_{5}(1)$; $Q_{7}(3)$\\
12 & $(9,10,12)$ & $(2,3,4^{(2)},5^{(2)},6)$ & 20 & $3/5$ & 0 & $C_{2}$; $3Q_{4}(2)$; $2Q_{5}(2)$\\
13 & $(10,12^{(2)})$ & $(2,3,4^{(2)},5,6,8)$ & 8 & $1/2$ & 0 & $C_{2}$; $4Q_{4}(2)$; $Q_{8}(2)$\\
14 & $(10,12^{(2)})$ & $(3,4^{(3)},5,6^{(2)})$ & 12 & $1/3$ & 1 & $C_{2}$; $4Q_{3}(1)$; $9Q_{4}(2)$\\
15 & $(10,12,14)$ & $(2,4^{(2)},5,6^{(2)},7)$ & 12 & $1/3$ & 0 & $C_{2}$; $3Q_{4}(2)$; $2Q_{6}(2)$\\
16 & $(10,12,14)$ & $(3^{(2)},4,5^{(2)},7^{(2)})$ & 105 & $32/105$ & 1 & $4Q_{3}(1)$; $2Q_{5}(1)$; $2Q_{7}(3)$\\
17 & $(12,13,15)$ & $(3,4,5^{(2)},6,7,8)$ & 280 & $13/70$ & 1 & $C_{2}$; $Q_{4}(2)$; $3Q_{5}(2)$; $Q_{7}(3)$; $Q_{8}(2)$\\
18 & $(12,14,15)$ & $(3,4,5^{(2)},6,7,9)$ & 45 & $8/45$ & 1 & $3Q_{3}(1)$; $3Q_{5}(2)$; $Q_{9}(4)$\\
19 & $(12,14,15)$ & $(3,4,5,6^{(2)},7,8)$ & 24 & $1/6$ & 1 & $C_{2}$; $4Q_{3}(1)$; $Q_{4}(2)$; $2Q_{6}(2)$; $Q_{8}(2)$\\
20 & $(12,14,16)$ & $(2,3,4,6,7,8,10)$ & 30 & $4/15$ & 0 & $C_{2}$; $2Q_{3}(1)$; $Q_{10}(4)$\\
21 & $(12,14,16)$ & $(4^{(2)},5,6^{(2)},7,8)$ & 60 & $2/15$ & 1 & $C_{2}$; $6Q_{4}(2)$; $Q_{5}(2)$; $2Q_{6}(2)$\\
22 & $(12,14,18)$ & $(2,4,6^{(2)},7,8,9)$ & 24 & $1/6$ & 0 & $C_{2}$; $2Q_{3}(1)$; $Q_{4}(2)$; $Q_{8}(2)$\\
23 & $(14,15,16)$ & $(3,4,5,6,7,8,10)$ & 60 & $2/15$ & 1 & $C_{2}$; $2Q_{3}(1)$; $2Q_{4}(2)$; $Q_{5}(1)$; $Q_{6}(2)$; $Q_{10}(4)$\\
\end{longtable}
\endgroup

\begingroup
\fontsize{9}{11}\selectfont
\setlength{\tabcolsep}{3pt}
\renewcommand{\arraystretch}{1.15}
\tableclearance{71pt}
\begin{longtable}{@{}r >{\raggedright\arraybackslash}p{.14\textwidth} >{\raggedright\arraybackslash}p{.23\textwidth} r r r >{\raggedright\arraybackslash}p{.30\textwidth}@{}}
\caption{Canonical 3-fold WCIs with $\alpha=2$ and $c=4$ (1 entry).}\label{tab:a2c4}\\
\toprule
No. & Multidegree $\mathbf d$ & Weights $\mathbf a$ & $h$ & $K_X^3$ & $\chi$ & Singularities \\\midrule
\endfirsthead
\multicolumn{7}{c}{\tablename\ \thetable\ (continued from the previous page)}\\
\toprule
No. & Multidegree $\mathbf d$ & Weights $\mathbf a$ & $h$ & $K_X^3$ & $\chi$ & Singularities \\\midrule
\endhead
\midrule\multicolumn{7}{r}{\emph{Continued on the next page}}\\
\endfoot
\bottomrule
\endlastfoot
1 & $(4^{(2)},6^{(2)})$ & $(2^{(6)},3^{(2)})$ & 2 & $8$ & -5 & $C_{2}$\\
\end{longtable}
\endgroup

The codimension-four table is complete. Proposition~\ref{prop:highc-bound} proves $a_7\le26$ for amplitude $2$, and the finite verification in Proposition~\ref{prop:highc-classification} leaves exactly the displayed family. Its locus $C_2$ is the complete-intersection curve of type $(2,2,3,3)$ in $\mathbb P^5$ and has genus $73$. The same verification excludes codimension at least $5$. The bound and its proof are given in Section~\ref{sec:classification-proofs}.

\subsection{Canonical WCIs with amplitude 3}
The amplitude-$3$ lists contain canonical nonterminal points and singular curves in addition to terminal quotient points. The hypersurface table is complete: Proposition~\ref{prop:hypersurface-completeness} identifies the $18$ entries with weights greater than $1$ inside Brown--Kasprzyk's classification of $76$ canonical hypersurfaces. In particular its largest weight is at most $30$ and its degree at most $60$. 

\begingroup
\fontsize{9}{11}\selectfont
\setlength{\tabcolsep}{3pt}
\renewcommand{\arraystretch}{1.15}
\tableclearance{90pt}
\begin{longtable}{@{}r >{\raggedright\arraybackslash}p{.14\textwidth} >{\raggedright\arraybackslash}p{.23\textwidth} r r r >{\raggedright\arraybackslash}p{.30\textwidth}@{}}
\caption{Canonical 3-fold WCIs with $\alpha=3$ and $c=1$ (18 entries).}\label{tab:a3c1}\\
\toprule
No. & Multidegree $\mathbf d$ & Weights $\mathbf a$ & $h$ & $K_X^3$ & $\chi$ & Singularities \\\midrule
\endfirsthead
\multicolumn{7}{c}{\tablename\ \thetable\ (continued from the previous page)}\\
\toprule
No. & Multidegree $\mathbf d$ & Weights $\mathbf a$ & $h$ & $K_X^3$ & $\chi$ & Singularities \\\midrule
\endhead
\midrule\multicolumn{7}{r}{\emph{Continued on the next page}}\\
\endfoot
\bottomrule
\endlastfoot
1 & $(18)$ & $(2^{(2)},3^{(2)},5)$ & 30 & $27/10$ & -1 & $9Q_{2}(1)$; $Q_{5}(1)$; $6P_{3}(1,1,1)$\\
2 & $(20)$ & $(2^{(2)},3,5^{(2)})$ & 30 & $9/5$ & 0 & $10Q_{2}(1)$; $4Q_{5}(1)$; $P_{3}(1,1,1)$\\
3 & $(20)$ & $(2,3^{(2)},4,5)$ & 6 & $3/2$ & -1 & $C_{3}$; $5Q_{2}(1)$\\
4 & $(21)$ & $(2,3^{(3)},7)$ & 6 & $3/2$ & -2 & $C_{3}$; $Q_{2}(1)$\\
5 & $(24)$ & $(2,3,4,5,7)$ & 70 & $27/35$ & 0 & $6Q_{2}(1)$; $Q_{5}(1)$; $Q_{7}(2)$\\
6 & $(26)$ & $(2^{(2)},3^{(2)},13)$ & 6 & $3/2$ & -1 & $C_{3}$; $13Q_{2}(1)$\\
7 & $(28)$ & $(3,4,5,6,7)$ & 30 & $3/10$ & 0 & $C_{3}$; $2Q_{2}(1)$; $Q_{5}(2)$; $Q_{6}(3)$\\
8 & $(30)$ & $(2^{(2)},3,5,15)$ & 30 & $9/10$ & 0 & $15Q_{2}(1)$; $2Q_{5}(1)$; $2P_{3}(1,1,1)$\\
9 & $(30)$ & $(3,4,5,6,9)$ & 36 & $1/4$ & 0 & $C_{3}$; $2Q_{2}(1)$; $Q_{4}(1)$; $Q_{9}(3)$\\
10 & $(34)$ & $(2,3,4,5,17)$ & 60 & $9/20$ & 0 & $8Q_{2}(1)$; $Q_{4}(1)$; $Q_{5}(1)$; $P_{3}(1,1,1)$\\
11 & $(34)$ & $(4,5,6,7,9)$ & 1260 & $17/140$ & 1 & $C_{3}$; $2Q_{2}(1)$; $Q_{4}(1)$; $Q_{5}(2)$; $Q_{6}(3)$; $Q_{7}(2)$; $Q_{9}(3)$\\
12 & $(38)$ & $(2,3,5,6,19)$ & 30 & $3/10$ & 0 & $C_{3}$; $6Q_{2}(1)$; $Q_{5}(2)$; $Q_{6}(3)$\\
13 & $(42)$ & $(2,4,5,7,21)$ & 140 & $27/140$ & 1 & $10Q_{2}(1)$; $Q_{4}(1)$; $Q_{5}(2)$; $2Q_{7}(2)$\\
14 & $(50)$ & $(2,5,6,9,25)$ & 90 & $1/10$ & 1 & $C_{3}$; $8Q_{2}(1)$; $2Q_{5}(2)$; $Q_{6}(3)$; $Q_{9}(3)$\\
15 & $(50)$ & $(2,5,7,8,25)$ & 280 & $27/280$ & 1 & $6Q_{2}(1)$; $2Q_{5}(1)$; $Q_{7}(2)$; $Q_{8}(3)$\\
16 & $(54)$ & $(4,5,6,9,27)$ & 180 & $1/20$ & 1 & $C_{3}$; $4Q_{2}(1)$; $Q_{4}(1)$; $Q_{5}(2)$; $2Q_{9}(3)$\\
17 & $(58)$ & $(4,6,7,9,29)$ & 252 & $1/28$ & 1 & $C_{3}$; $4Q_{2}(1)$; $Q_{4}(1)$; $Q_{6}(3)$; $Q_{7}(3)$; $Q_{9}(3)$\\
18 & $(60)$ & $(4,5,7,11,30)$ & 770 & $27/770$ & 1 & $Q_{2}(1)$; $2Q_{5}(2)$; $Q_{7}(2)$; $Q_{11}(2)$\\
\end{longtable}
\endgroup

\paragraph{Codimension 2.}
Table~\ref{tab:a3c2} is complete. The finite parametrization and exact verification in Proposition~\ref{prop:alpha3-c2-completeness} recover precisely its $90$ families without an experimental weight cutoff. Each satisfies the full coordinate-stratum quasi-smoothness criterion~\cite[Proposition~3.1]{5}, and every local quotient type satisfies the Reid--Tai test. In particular, the largest weight is at most $21$.

\begingroup
\fontsize{9}{11}\selectfont
\setlength{\tabcolsep}{3pt}
\renewcommand{\arraystretch}{1.15}
\tableclearance{90pt}
\begin{longtable}{@{}r >{\raggedright\arraybackslash}p{.14\textwidth} >{\raggedright\arraybackslash}p{.23\textwidth} r r r >{\raggedright\arraybackslash}p{.30\textwidth}@{}}
\caption{Canonical 3-fold WCIs with $\alpha=3$ and $c=2$ (90 entries).}\label{tab:a3c2}\\
\toprule
No. & Multidegree $\mathbf d$ & Weights $\mathbf a$ & $h$ & $K_X^3$ & $\chi$ & Singularities \\\midrule
\endfirsthead
\multicolumn{7}{c}{\tablename\ \thetable\ (continued from the previous page)}\\
\toprule
No. & Multidegree $\mathbf d$ & Weights $\mathbf a$ & $h$ & $K_X^3$ & $\chi$ & Singularities \\\midrule
\endhead
\midrule\multicolumn{7}{r}{\emph{Continued on the next page}}\\
\endfoot
\bottomrule
\endlastfoot
1 & $(6,12)$ & $(2^{(3)},3^{(3)})$ & 6 & $9$ & -2 & $18Q_{2}(1)$; $8P_{3}(1,1,1)$\\
2 & $(6,15)$ & $(2^{(2)},3^{(3)},5)$ & 6 & $9/2$ & -2 & $3Q_{2}(1)$; $10P_{3}(1,1,1)$\\
3 & $(6,18)$ & $(2^{(3)},3^{(2)},9)$ & 6 & $9/2$ & -1 & $27Q_{2}(1)$; $4P_{3}(1,1,1)$\\
4 & $(6,20)$ & $(2^{(2)},3^{(3)},10)$ & 6 & $3$ & -2 & $C_{3}$; $6Q_{2}(1)$\\
5 & $(8,12)$ & $(2^{(3)},3^{(2)},5)$ & 30 & $36/5$ & -1 & $24Q_{2}(1)$; $Q_{5}(1)$; $4P_{3}(1,1,1)$\\
6 & $(8,12)$ & $(2^{(2)},3^{(3)},4)$ & 6 & $6$ & -2 & $C_{3}$; $12Q_{2}(1)$\\
7 & $(8,14)$ & $(2^{(3)},3^{(2)},7)$ & 6 & $6$ & -1 & $C_{3}$; $28Q_{2}(1)$\\
8 & $(8,14)$ & $(2^{(2)},3^{(2)},4,5)$ & 30 & $21/5$ & -1 & $C_{3}$; $14Q_{2}(1)$; $Q_{5}(1)$\\
9 & $(8,15)$ & $(2^{(2)},3^{(2)},5^{(2)})$ & 30 & $18/5$ & -1 & $4Q_{2}(1)$; $3Q_{5}(1)$; $5P_{3}(1,1,1)$\\
10 & $(8,15)$ & $(2,3^{(3)},4,5)$ & 6 & $3$ & -2 & $C_{3}$; $2Q_{2}(1)$\\
11 & $(8,18)$ & $(2^{(2)},3^{(2)},4,9)$ & 6 & $3$ & -1 & $C_{3}$; $18Q_{2}(1)$\\
12 & $(8,18)$ & $(2,3^{(2)},4,5,6)$ & 30 & $9/5$ & -1 & $C_{3}$; $6Q_{2}(1)$; $Q_{5}(2)$\\
13 & $(8,20)$ & $(2^{(2)},3^{(2)},5,10)$ & 30 & $12/5$ & -1 & $C_{3}$; $8Q_{2}(1)$; $2Q_{5}(1)$\\
14 & $(8,22)$ & $(2^{(2)},3,4,5,11)$ & 30 & $9/5$ & 0 & $22Q_{2}(1)$; $Q_{5}(2)$; $P_{3}(1,1,1)$\\
15 & $(8,24)$ & $(2,3^{(2)},4,5,12)$ & 30 & $6/5$ & -1 & $C_{3}$; $4Q_{2}(1)$; $Q_{5}(1)$\\
16 & $(8,26)$ & $(2^{(2)},3,5,6,13)$ & 30 & $6/5$ & 0 & $C_{3}$; $17Q_{2}(1)$; $Q_{5}(1)$; $Q_{6}(3)$\\
17 & $(8,30)$ & $(2,3,4,5,6,15)$ & 30 & $3/5$ & 0 & $C_{3}$; $10Q_{2}(1)$; $2Q_{5}(2)$\\
18 & $(9,12)$ & $(2,3^{(4)},4)$ & 6 & $9/2$ & -3 & $C_{3}$; $3Q_{2}(1)$\\
19 & $(9,14)$ & $(2^{(2)},3^{(3)},7)$ & 6 & $9/2$ & -2 & $C_{3}$; $7Q_{2}(1)$\\
20 & $(10,12)$ & $(2^{(3)},3,5^{(2)})$ & 10 & $27/5$ & 0 & $30Q_{2}(1)$; $2Q_{5}(1)$\\
21 & $(10,12)$ & $(2^{(2)},3^{(2)},4,5)$ & 6 & $9/2$ & -1 & $15Q_{2}(1)$; $4P_{3}(1,1,1)$\\
22 & $(10,14)$ & $(2^{(3)},3,5,7)$ & 6 & $9/2$ & 0 & $35Q_{2}(1)$; $P_{3}(1,1,1)$\\
23 & $(10,14)$ & $(2^{(2)},3,4,5^{(2)})$ & 60 & $63/20$ & 0 & $17Q_{2}(1)$; $Q_{4}(1)$; $2Q_{5}(1)$; $P_{3}(1,1,1)$\\
24 & $(10,15)$ & $(2^{(2)},3,5^{(3)})$ & 10 & $27/10$ & 0 & $5Q_{2}(1)$; $6Q_{5}(1)$\\
25 & $(10,15)$ & $(2,3^{(2)},4,5^{(2)})$ & 12 & $9/4$ & -1 & $2Q_{2}(1)$; $Q_{4}(1)$; $5P_{3}(1,1,1)$\\
26 & $(10,16)$ & $(2^{(2)},3,4,5,7)$ & 42 & $18/7$ & 0 & $20Q_{2}(1)$; $Q_{7}(2)$; $P_{3}(1,1,1)$\\
27 & $(10,18)$ & $(2^{(2)},3,4,5,9)$ & 12 & $9/4$ & 0 & $22Q_{2}(1)$; $Q_{4}(1)$; $2P_{3}(1,1,1)$\\
28 & $(10,18)$ & $(2^{(2)},3,5^{(2)},8)$ & 40 & $81/40$ & 0 & $11Q_{2}(1)$; $2Q_{5}(1)$; $Q_{8}(1)$\\
29 & $(10,18)$ & $(2,3,4,5^{(2)},6)$ & 60 & $27/20$ & 0 & $7Q_{2}(1)$; $Q_{4}(1)$; $2Q_{5}(2)$; $3P_{3}(1,1,1)$\\
30 & $(10,19)$ & $(2,3,4,5^{(2)},7)$ & 420 & $171/140$ & 0 & $2Q_{2}(1)$; $Q_{4}(1)$; $2Q_{5}(1)$; $Q_{7}(2)$; $P_{3}(1,1,1)$\\
31 & $(10,20)$ & $(2,3,4,5^{(2)},8)$ & 24 & $9/8$ & 0 & $5Q_{2}(1)$; $2Q_{4}(1)$; $Q_{8}(1)$; $P_{3}(1,1,1)$\\
32 & $(10,20)$ & $(2,3,4,5,6,7)$ & 42 & $15/14$ & 0 & $C_{3}$; $8Q_{2}(1)$; $Q_{6}(3)$; $Q_{7}(2)$\\
33 & $(10,22)$ & $(2^{(2)},4,5^{(2)},11)$ & 20 & $27/20$ & 1 & $27Q_{2}(1)$; $Q_{4}(1)$; $2Q_{5}(2)$\\
34 & $(10,24)$ & $(2,3,4,5^{(2)},12)$ & 60 & $9/10$ & 0 & $4Q_{2}(1)$; $2Q_{4}(1)$; $2Q_{5}(1)$; $2P_{3}(1,1,1)$\\
35 & $(10,27)$ & $(3,4,5,6,7,9)$ & 84 & $9/28$ & 0 & $C_{3}$; $Q_{4}(1)$; $Q_{6}(3)$; $Q_{7}(2)$\\
36 & $(10,28)$ & $(2,3,4,5,7,14)$ & 42 & $9/14$ & 0 & $5Q_{2}(1)$; $2Q_{7}(2)$; $P_{3}(1,1,1)$\\
37 & $(10,30)$ & $(2,4,5^{(2)},6,15)$ & 60 & $9/20$ & 1 & $12Q_{2}(1)$; $Q_{4}(1)$; $4Q_{5}(2)$; $P_{3}(1,1,1)$\\
38 & $(12^{(2)})$ & $(2,3^{(3)},4,6)$ & 6 & $3$ & -2 & $C_{3}$; $6Q_{2}(1)$\\
39 & $(12,14)$ & $(2^{(2)},3^{(2)},6,7)$ & 6 & $3$ & -1 & $C_{3}$; $14Q_{2}(1)$\\
40 & $(12,14)$ & $(2^{(2)},3,4,5,7)$ & 10 & $27/10$ & 0 & $21Q_{2}(1)$; $Q_{5}(1)$\\
41 & $(12,15)$ & $(3^{(3)},4,5,6)$ & 6 & $3/2$ & -2 & $C_{3}$; $Q_{2}(1)$\\
42 & $(12,18)$ & $(2^{(2)},3,5,6,9)$ & 30 & $9/5$ & 0 & $18Q_{2}(1)$; $Q_{5}(2)$; $4P_{3}(1,1,1)$\\
43 & $(12,18)$ & $(2,3^{(2)},4,6,9)$ & 6 & $3/2$ & -1 & $C_{3}$; $9Q_{2}(1)$\\
44 & $(12,20)$ & $(2,3,4,5,6,9)$ & 18 & $1$ & 0 & $C_{3}$; $10Q_{2}(1)$; $Q_{9}(3)$\\
45 & $(12,20)$ & $(2,4,5^{(2)},6,7)$ & 70 & $27/35$ & 1 & $10Q_{2}(1)$; $4Q_{5}(2)$; $Q_{7}(2)$\\
46 & $(12,20)$ & $(3,4^{(2)},5,6,7)$ & 42 & $9/14$ & 0 & $5Q_{2}(1)$; $Q_{7}(1)$; $2P_{3}(1,1,1)$\\
47 & $(12,21)$ & $(2,3^{(2)},6,7,9)$ & 18 & $1$ & -1 & $C_{3}$; $2Q_{2}(1)$; $Q_{9}(3)$\\
48 & $(12,30)$ & $(2,4,5,6,7,15)$ & 70 & $27/70$ & 1 & $15Q_{2}(1)$; $2Q_{5}(2)$; $Q_{7}(3)$\\
49 & $(12,34)$ & $(4^{(2)},5,6,7,17)$ & 140 & $27/140$ & 1 & $7Q_{2}(1)$; $3Q_{4}(1)$; $Q_{5}(2)$; $Q_{7}(1)$\\
50 & $(14,15)$ & $(2,3^{(2)},5,6,7)$ & 6 & $3/2$ & -1 & $C_{3}$; $2Q_{2}(1)$; $Q_{6}(3)$\\
51 & $(14,15)$ & $(2,3,4,5^{(2)},7)$ & 20 & $27/20$ & 0 & $3Q_{2}(1)$; $Q_{4}(1)$; $3Q_{5}(1)$\\
52 & $(14,16)$ & $(2,3,4,5,6,7)$ & 30 & $6/5$ & 0 & $C_{3}$; $9Q_{2}(1)$; $Q_{5}(1)$; $Q_{6}(3)$\\
53 & $(14,18)$ & $(2^{(2)},3,6,7,9)$ & 6 & $3/2$ & 0 & $C_{3}$; $21Q_{2}(1)$\\
54 & $(14,18)$ & $(2,3^{(2)},5,7,9)$ & 15 & $6/5$ & -1 & $C_{3}$; $Q_{5}(1)$\\
55 & $(14,18)$ & $(2,3,4,5,6,9)$ & 60 & $21/20$ & 0 & $C_{3}$; $10Q_{2}(1)$; $Q_{4}(1)$; $Q_{5}(2)$\\
56 & $(14,20)$ & $(2^{(2)},5,6,7,9)$ & 18 & $1$ & 1 & $C_{3}$; $23Q_{2}(1)$; $Q_{6}(3)$; $Q_{9}(3)$\\
57 & $(14,20)$ & $(2,3,4,5,7,10)$ & 30 & $9/10$ & 0 & $7Q_{2}(1)$; $2Q_{5}(1)$; $P_{3}(1,1,1)$\\
58 & $(14,21)$ & $(2,3,5,6,7,9)$ & 90 & $7/10$ & 0 & $C_{3}$; $2Q_{2}(1)$; $Q_{5}(1)$; $Q_{6}(3)$; $Q_{9}(3)$\\
59 & $(14,22)$ & $(2,4,5,6,7,9)$ & 180 & $11/20$ & 1 & $C_{3}$; $12Q_{2}(1)$; $Q_{4}(1)$; $Q_{5}(2)$; $Q_{6}(3)$; $Q_{9}(3)$\\
60 & $(14,26)$ & $(2,5,6,7,8,9)$ & 360 & $13/40$ & 1 & $C_{3}$; $7Q_{2}(1)$; $Q_{5}(1)$; $Q_{6}(3)$; $Q_{8}(3)$; $Q_{9}(3)$\\
61 & $(14,27)$ & $(2,3,5,7,9,12)$ & 60 & $9/20$ & 0 & $C_{3}$; $Q_{2}(1)$; $Q_{5}(1)$; $Q_{12}(3)$\\
62 & $(14,27)$ & $(2,5,6,7,9^{(2)})$ & 90 & $3/10$ & 1 & $C_{3}$; $2Q_{2}(1)$; $Q_{5}(2)$; $Q_{6}(3)$; $3Q_{9}(3)$\\
63 & $(14,30)$ & $(2,3,5,7,9,15)$ & 45 & $2/5$ & 0 & $C_{3}$; $2Q_{5}(1)$; $Q_{9}(3)$\\
64 & $(14,30)$ & $(2,5,6,7,9,12)$ & 36 & $1/4$ & 1 & $C_{3}$; $5Q_{2}(1)$; $2Q_{6}(3)$; $Q_{9}(3)$; $Q_{12}(3)$\\
65 & $(14,36)$ & $(2,5,6,7,9,18)$ & 90 & $1/5$ & 1 & $C_{3}$; $4Q_{2}(1)$; $Q_{5}(1)$; $2Q_{6}(3)$; $2Q_{9}(3)$\\
66 & $(14,36)$ & $(5,6,7,8,9,12)$ & 120 & $3/40$ & 1 & $C_{3}$; $Q_{4}(1)$; $Q_{5}(1)$; $3Q_{6}(3)$; $Q_{8}(3)$\\
67 & $(15,18)$ & $(2,3,5^{(2)},6,9)$ & 30 & $9/10$ & 0 & $3Q_{2}(1)$; $3Q_{5}(2)$; $5P_{3}(1,1,1)$\\
68 & $(15,18)$ & $(3^{(2)},4,5,6,9)$ & 12 & $3/4$ & -1 & $C_{3}$; $Q_{2}(1)$; $Q_{4}(1)$\\
69 & $(16,20)$ & $(2,4,5,6,7,9)$ & 126 & $4/7$ & 1 & $C_{3}$; $13Q_{2}(1)$; $Q_{6}(3)$; $Q_{7}(2)$; $Q_{9}(3)$\\
70 & $(16,22)$ & $(2^{(2)},5,7,8,11)$ & 70 & $27/35$ & 1 & $22Q_{2}(1)$; $Q_{5}(1)$; $Q_{7}(2)$\\
71 & $(16,29)$ & $(2,5,7,8,9,11)$ & 6930 & $87/385$ & 1 & $2Q_{2}(1)$; $Q_{5}(1)$; $Q_{7}(2)$; $Q_{11}(4)$; $P_{9}(1,4,7)$\\
72 & $(16,40)$ & $(2,5,7,8,11,20)$ & 770 & $54/385$ & 1 & $4Q_{2}(1)$; $2Q_{5}(1)$; $Q_{7}(3)$; $Q_{11}(4)$\\
73 & $(18^{(2)})$ & $(2,3,4,6,9^{(2)})$ & 12 & $3/4$ & 0 & $C_{3}$; $13Q_{2}(1)$; $Q_{4}(1)$\\
74 & $(18,20)$ & $(2,3,5,6,9,10)$ & 30 & $3/5$ & 0 & $C_{3}$; $6Q_{2}(1)$; $2Q_{5}(2)$\\
75 & $(18,20)$ & $(2,4,5,6,9^{(2)})$ & 18 & $1/2$ & 1 & $C_{3}$; $15Q_{2}(1)$; $2Q_{9}(3)$\\
76 & $(18,20)$ & $(4^{(2)},5,6,7,9)$ & 84 & $9/28$ & 1 & $5Q_{2}(1)$; $5Q_{4}(1)$; $Q_{7}(2)$; $P_{3}(1,1,1)$\\
77 & $(18,21)$ & $(2,3,6,7,9^{(2)})$ & 18 & $1/2$ & 0 & $C_{3}$; $3Q_{2}(1)$; $2Q_{9}(3)$\\
78 & $(18,21)$ & $(3,5,6^{(2)},7,9)$ & 30 & $3/10$ & 0 & $C_{3}$; $Q_{5}(2)$; $3Q_{6}(3)$\\
79 & $(18,24)$ & $(2,3,5,8,9,12)$ & 60 & $9/20$ & 0 & $4Q_{2}(1)$; $Q_{4}(1)$; $Q_{5}(1)$; $4P_{3}(1,1,1)$\\
80 & $(18,24)$ & $(2,5,6,8,9^{(2)})$ & 90 & $3/10$ & 1 & $9Q_{2}(1)$; $Q_{5}(2)$; $2P_{3}(1,1,1)$; $2P_{9}(1,4,7)$\\
81 & $(18,24)$ & $(3,4,5,6,9,12)$ & 60 & $3/10$ & 0 & $C_{3}$; $2Q_{2}(1)$; $2Q_{4}(1)$; $Q_{5}(2)$\\
82 & $(18,26)$ & $(2,5,6^{(2)},9,13)$ & 30 & $3/10$ & 1 & $C_{3}$; $12Q_{2}(1)$; $Q_{5}(2)$; $3Q_{6}(3)$\\
83 & $(18,30)$ & $(2,3,6,9,10,15)$ & 30 & $3/10$ & 0 & $C_{3}$; $9Q_{2}(1)$; $Q_{5}(2)$\\
84 & $(18,30)$ & $(2,5,6,8,9,15)$ & 120 & $9/40$ & 1 & $11Q_{2}(1)$; $2Q_{5}(2)$; $Q_{8}(3)$; $2P_{3}(1,1,1)$\\
85 & $(20,24)$ & $(2,5,6,8,9,11)$ & 198 & $3/11$ & 1 & $10Q_{2}(1)$; $Q_{11}(5)$; $P_{3}(1,1,1)$; $P_{9}(1,4,7)$\\
86 & $(24,30)$ & $(2,5,8,9,12,15)$ & 180 & $3/20$ & 1 & $7Q_{2}(1)$; $Q_{4}(1)$; $2Q_{5}(1)$; $P_{3}(1,1,1)$; $P_{9}(1,4,7)$\\
87 & $(24,30)$ & $(4,5,6,9,12,15)$ & 180 & $1/10$ & 1 & $C_{3}$; $4Q_{2}(1)$; $2Q_{4}(1)$; $2Q_{5}(2)$; $Q_{9}(3)$\\
88 & $(28,30)$ & $(4,6,7,10,13,15)$ & 390 & $9/130$ & 1 & $7Q_{2}(1)$; $Q_{5}(2)$; $Q_{13}(6)$; $P_{3}(1,1,1)$\\
89 & $(30,36)$ & $(2,7,9,12,15,18)$ & 126 & $1/14$ & 1 & $C_{3}$; $5Q_{2}(1)$; $Q_{7}(2)$; $2Q_{9}(3)$\\
90 & $(30,42)$ & $(4,6,9,14,15,21)$ & 252 & $1/28$ & 1 & $C_{3}$; $7Q_{2}(1)$; $Q_{4}(1)$; $Q_{7}(3)$; $Q_{9}(3)$\\
\end{longtable}
\endgroup

\paragraph{Codimension 3.}
Table~\ref{tab:a3c3} is complete. Proposition~\ref{prop:alpha3-c3-completeness} proves that precisely its $59$ families occur, with largest weight at most $15$ and largest degree at most $30$. Each displayed tuple passes the exact quasi-smoothness criterion of Pizzato--Sano--Tasin~\cite[Proposition~3.1]{5} and the Reid--Tai test on every quotient stratum. The 2 tuples $X_{5,6,12}\subset\mathbb P(2^{(2)},3^{(4)},4)$ and $X_{10,14,18}\subset\mathbb P(2,4,5,6^{(2)},7,9)$ fail the full criterion; direct characteristic-zero obstructions are given in Example~\ref{ex:excluded-c3-tuples}.

\begingroup
\fontsize{9}{11}\selectfont
\setlength{\tabcolsep}{3pt}
\renewcommand{\arraystretch}{1.15}
\tableclearance{90pt}
\begin{longtable}{@{}r >{\raggedright\arraybackslash}p{.14\textwidth} >{\raggedright\arraybackslash}p{.23\textwidth} r r r >{\raggedright\arraybackslash}p{.30\textwidth}@{}}
\caption{Canonical 3-fold WCIs with $\alpha=3$ and $c=3$ (59 entries).}\label{tab:a3c3}\\
\toprule
No. & Multidegree $\mathbf d$ & Weights $\mathbf a$ & $h$ & $K_X^3$ & $\chi$ & Singularities \\\midrule
\endfirsthead
\multicolumn{7}{c}{\tablename\ \thetable\ (continued from the previous page)}\\
\toprule
No. & Multidegree $\mathbf d$ & Weights $\mathbf a$ & $h$ & $K_X^3$ & $\chi$ & Singularities \\\midrule
\endhead
\midrule\multicolumn{7}{r}{\emph{Continued on the next page}}\\
\endfoot
\bottomrule
\endlastfoot
1 & $(5,6,14)$ & $(2^{(3)},3^{(3)},7)$ & 6 & $15/2$ & -2 & $C_{3}$; $21Q_{2}(1)$\\
2 & $(6^{(2)},8)$ & $(2^{(4)},3^{(3)})$ & 6 & $18$ & -2 & $36Q_{2}(1)$; $4P_{3}(1,1,1)$\\
3 & $(6^{(2)},9)$ & $(2^{(3)},3^{(4)})$ & 6 & $27/2$ & -3 & $9Q_{2}(1)$; $12P_{3}(1,1,1)$\\
4 & $(6^{(2)},10)$ & $(2^{(4)},3^{(2)},5)$ & 2 & $27/2$ & -1 & $45Q_{2}(1)$\\
5 & $(6^{(2)},12)$ & $(2,3^{(5)},4)$ & 3 & $6$ & -4 & $C_{3}$\\
6 & $(6^{(2)},14)$ & $(2^{(2)},3^{(4)},7)$ & 3 & $6$ & -3 & $C_{3}$\\
7 & $(6,8^{(2)})$ & $(2^{(3)},3^{(3)},4)$ & 6 & $12$ & -2 & $C_{3}$; $24Q_{2}(1)$\\
8 & $(6,8,9)$ & $(2^{(2)},3^{(4)},4)$ & 6 & $9$ & -3 & $C_{3}$; $6Q_{2}(1)$\\
9 & $(6,8,10)$ & $(2^{(3)},3^{(2)},4,5)$ & 6 & $9$ & -1 & $30Q_{2}(1)$; $2P_{3}(1,1,1)$\\
10 & $(6,10^{(2)})$ & $(2^{(3)},3,4,5^{(2)})$ & 4 & $27/4$ & 0 & $37Q_{2}(1)$; $Q_{4}(1)$\\
11 & $(8^{(2)},9)$ & $(2^{(2)},3^{(3)},4,5)$ & 30 & $36/5$ & -2 & $C_{3}$; $8Q_{2}(1)$; $Q_{5}(1)$\\
12 & $(8^{(2)},10)$ & $(2^{(2)},3^{(2)},4^{(2)},5)$ & 6 & $6$ & -1 & $C_{3}$; $20Q_{2}(1)$\\
13 & $(8^{(2)},12)$ & $(2^{(2)},3^{(2)},4,5,6)$ & 30 & $24/5$ & -1 & $C_{3}$; $16Q_{2}(1)$; $Q_{5}(2)$\\
14 & $(8,9,10)$ & $(2^{(2)},3^{(2)},4,5^{(2)})$ & 30 & $27/5$ & -1 & $10Q_{2}(1)$; $2Q_{5}(1)$; $3P_{3}(1,1,1)$\\
15 & $(8,10^{(2)})$ & $(2^{(2)},3,4^{(2)},5^{(2)})$ & 12 & $9/2$ & 0 & $24Q_{2}(1)$; $2Q_{4}(1)$; $P_{3}(1,1,1)$\\
16 & $(8,10,12)$ & $(2^{(2)},3,4,5^{(2)},6)$ & 30 & $18/5$ & 0 & $20Q_{2}(1)$; $2Q_{5}(2)$; $2P_{3}(1,1,1)$\\
17 & $(8,10,12)$ & $(2,3^{(2)},4^{(2)},5,6)$ & 6 & $3$ & -1 & $C_{3}$; $10Q_{2}(1)$\\
18 & $(8,10,14)$ & $(2^{(2)},3,4,5,6,7)$ & 6 & $3$ & 0 & $C_{3}$; $23Q_{2}(1)$; $Q_{6}(3)$\\
19 & $(8,10,14)$ & $(2,3^{(2)},4,5^{(2)},7)$ & 15 & $12/5$ & -1 & $C_{3}$; $2Q_{5}(1)$\\
20 & $(8,10,18)$ & $(2,3,4^{(2)},5,6,9)$ & 12 & $3/2$ & 0 & $C_{3}$; $14Q_{2}(1)$; $2Q_{4}(1)$\\
21 & $(8,12,14)$ & $(2,3,4^{(2)},5,6,7)$ & 30 & $9/5$ & 0 & $14Q_{2}(1)$; $Q_{5}(2)$; $2P_{3}(1,1,1)$\\
22 & $(9,10^{(2)})$ & $(2^{(2)},3,4,5^{(3)})$ & 20 & $81/20$ & 0 & $12Q_{2}(1)$; $Q_{4}(1)$; $4Q_{5}(1)$\\
23 & $(9,10,12)$ & $(2^{(2)},3,4,5^{(2)},7)$ & 70 & $243/70$ & 0 & $15Q_{2}(1)$; $2Q_{5}(1)$; $Q_{7}(2)$\\
24 & $(10^{(2)},12)$ & $(2^{(2)},3,4,5^{(2)},8)$ & 8 & $27/8$ & 0 & $18Q_{2}(1)$; $Q_{4}(1)$; $Q_{8}(1)$\\
25 & $(10^{(2)},12)$ & $(2^{(2)},4,5^{(3)},6)$ & 10 & $27/10$ & 1 & $25Q_{2}(1)$; $4Q_{5}(2)$\\
26 & $(10^{(2)},12)$ & $(2,3^{(2)},4,5^{(2)},7)$ & 21 & $18/7$ & -1 & $Q_{7}(2)$; $4P_{3}(1,1,1)$\\
27 & $(10^{(2)},12)$ & $(2,3,4^{(2)},5^{(2)},6)$ & 12 & $9/4$ & 0 & $11Q_{2}(1)$; $3Q_{4}(1)$; $2P_{3}(1,1,1)$\\
28 & $(10,11,14)$ & $(2,3,4,5^{(2)},6,7)$ & 60 & $33/20$ & 0 & $C_{3}$; $5Q_{2}(1)$; $Q_{4}(1)$; $2Q_{5}(1)$; $Q_{6}(3)$\\
29 & $(10,12^{(2)})$ & $(3^{(2)},4^{(2)},5,6^{(2)})$ & 6 & $3/2$ & -1 & $C_{3}$; $5Q_{2}(1)$\\
30 & $(10,12,13)$ & $(2,3,4,5^{(2)},6,7)$ & 210 & $117/70$ & 0 & $5Q_{2}(1)$; $2Q_{5}(2)$; $Q_{7}(2)$; $2P_{3}(1,1,1)$\\
31 & $(10,12,14)$ & $(2,3,4,5^{(2)},7^{(2)})$ & 35 & $54/35$ & 0 & $2Q_{5}(1)$; $2Q_{7}(2)$\\
32 & $(10,12,14)$ & $(2,3,4,5,6^{(2)},7)$ & 6 & $3/2$ & 0 & $C_{3}$; $11Q_{2}(1)$; $2Q_{6}(3)$\\
33 & $(10,12,14)$ & $(2,4^{(2)},5^{(2)},6,7)$ & 20 & $27/20$ & 1 & $16Q_{2}(1)$; $3Q_{4}(1)$; $2Q_{5}(2)$\\
34 & $(10,12,15)$ & $(2,3,4,5^{(2)},7,8)$ & 56 & $81/56$ & 0 & $3Q_{2}(1)$; $Q_{4}(1)$; $Q_{7}(2)$; $Q_{8}(1)$\\
35 & $(10,12,16)$ & $(2,3,4,5,6,7,8)$ & 42 & $9/7$ & 0 & $10Q_{2}(1)$; $Q_{7}(3)$; $2P_{3}(1,1,1)$\\
36 & $(10,12,18)$ & $(3,4^{(2)},5,6^{(2)},9)$ & 12 & $3/4$ & 0 & $C_{3}$; $6Q_{2}(1)$; $3Q_{4}(1)$\\
37 & $(11,12,14)$ & $(2^{(2)},3,5,6,7,9)$ & 90 & $11/5$ & 0 & $C_{3}$; $14Q_{2}(1)$; $Q_{5}(1)$; $Q_{9}(3)$\\
38 & $(11,14,18)$ & $(2,3,5,6,7,8,9)$ & 120 & $33/40$ & 0 & $C_{3}$; $5Q_{2}(1)$; $Q_{5}(1)$; $Q_{8}(3)$\\
39 & $(12^{(2)},15)$ & $(3^{(2)},4,5,6^{(2)},9)$ & 18 & $1$ & -1 & $C_{3}$; $2Q_{2}(1)$; $Q_{9}(3)$\\
40 & $(12,13,14)$ & $(2,3,4,5,6,7,9)$ & 90 & $13/10$ & 0 & $C_{3}$; $7Q_{2}(1)$; $Q_{5}(2)$; $Q_{9}(3)$\\
41 & $(12,14,15)$ & $(2,3,5,6^{(2)},7,9)$ & 18 & $1$ & 0 & $C_{3}$; $4Q_{2}(1)$; $2Q_{6}(3)$; $Q_{9}(3)$\\
42 & $(12,14,16)$ & $(2,4,5,6,7^{(2)},8)$ & 70 & $27/35$ & 1 & $14Q_{2}(1)$; $Q_{5}(1)$; $2Q_{7}(3)$\\
43 & $(12,14,18)$ & $(2,3,5,6,7,9^{(2)})$ & 45 & $4/5$ & 0 & $C_{3}$; $Q_{5}(2)$; $2Q_{9}(3)$\\
44 & $(12,14,18)$ & $(2,4,5,6,7,8,9)$ & 40 & $27/40$ & 1 & $15Q_{2}(1)$; $Q_{4}(1)$; $Q_{5}(2)$; $Q_{8}(3)$\\
45 & $(12,14,20)$ & $(4^{(2)},5,6,7^{(2)},10)$ & 70 & $27/70$ & 1 & $7Q_{2}(1)$; $2Q_{5}(2)$; $2Q_{7}(1)$\\
46 & $(12,15,18)$ & $(3,4,5,6^{(2)},9^{(2)})$ & 18 & $1/2$ & 0 & $C_{3}$; $3Q_{2}(1)$; $2Q_{9}(3)$\\
47 & $(14,15,18)$ & $(2,3,5,6,7,9,12)$ & 12 & $3/4$ & 0 & $C_{3}$; $3Q_{2}(1)$; $Q_{6}(3)$; $Q_{12}(3)$\\
48 & $(14,15,18)$ & $(2,5,6^{(2)},7,9^{(2)})$ & 18 & $1/2$ & 1 & $C_{3}$; $6Q_{2}(1)$; $3Q_{6}(3)$; $2Q_{9}(3)$\\
49 & $(14,16,18)$ & $(2,3,5,7,8,9,11)$ & 165 & $36/55$ & 0 & $Q_{5}(1)$; $Q_{11}(4)$; $2P_{3}(1,1,1)$\\
50 & $(14,16,18)$ & $(2,5,6,7,8^{(2)},9)$ & 120 & $9/20$ & 1 & $10Q_{2}(1)$; $Q_{5}(1)$; $2Q_{8}(3)$; $P_{3}(1,1,1)$\\
51 & $(14,16,18)$ & $(4,5,6^{(2)},7,8,9)$ & 60 & $3/10$ & 1 & $C_{3}$; $5Q_{2}(1)$; $2Q_{4}(1)$; $Q_{5}(2)$; $3Q_{6}(3)$\\
52 & $(14,16,20)$ & $(2,5,6,7,8,9,10)$ & 90 & $2/5$ & 1 & $C_{3}$; $9Q_{2}(1)$; $2Q_{5}(1)$; $Q_{6}(3)$; $Q_{9}(3)$\\
53 & $(14,17,18)$ & $(2,5,6,7,8,9^{(2)})$ & 360 & $17/40$ & 1 & $C_{3}$; $5Q_{2}(1)$; $Q_{5}(2)$; $Q_{8}(3)$; $2Q_{9}(3)$\\
54 & $(14,18,20)$ & $(2,5,6,7,8,9,12)$ & 24 & $3/8$ & 1 & $C_{3}$; $8Q_{2}(1)$; $Q_{6}(3)$; $Q_{8}(3)$; $Q_{12}(3)$\\
55 & $(14,18,20)$ & $(4,5,6,7,8,9,10)$ & 120 & $9/40$ & 1 & $4Q_{2}(1)$; $2Q_{4}(1)$; $2Q_{5}(2)$; $Q_{8}(3)$; $P_{3}(1,1,1)$\\
56 & $(15,16,18)$ & $(2,4,5,7,8,9,11)$ & 308 & $81/154$ & 1 & $8Q_{2}(1)$; $2Q_{4}(1)$; $Q_{7}(2)$; $Q_{11}(4)$\\
57 & $(16,18,22)$ & $(2,5,7,8,9,11^{(2)})$ & 385 & $108/385$ & 1 & $Q_{5}(2)$; $Q_{7}(2)$; $2Q_{11}(4)$\\
58 & $(16,20,22)$ & $(4,6,7,8,9,10,11)$ & 126 & $1/7$ & 1 & $C_{3}$; $7Q_{2}(1)$; $Q_{6}(3)$; $Q_{7}(1)$; $Q_{9}(3)$\\
59 & $(18,24,30)$ & $(6,8,9^{(2)},10,12,15)$ & 180 & $1/20$ & 1 & $C_{3}$; $4Q_{2}(1)$; $Q_{4}(1)$; $Q_{5}(2)$; $2Q_{9}(3)$\\
\end{longtable}
\endgroup

\paragraph{Higher codimension.}
Propositions~\ref{prop:highc-bound} and~\ref{prop:highc-classification} prove completeness in codimension at least $4$: the five displayed families are all the amplitude-$3$ cases in codimension $4$, and there are none in higher codimension. The proof establishes $a_7\le39$ and explicit smaller bounds in higher codimension, followed by an exact finite verification. In rows $3$ and $5$, the loci $C_3$ have genus $1$ and $5$.

\begingroup
\fontsize{9}{11}\selectfont
\setlength{\tabcolsep}{3pt}
\renewcommand{\arraystretch}{1.15}
\tableclearance{155pt}
\begin{longtable}{@{}r >{\raggedright\arraybackslash}p{.14\textwidth} >{\raggedright\arraybackslash}p{.23\textwidth} r r r >{\raggedright\arraybackslash}p{.30\textwidth}@{}}
\caption{Canonical 3-fold WCIs with $\alpha=3$ and $c=4$ (5 entries).}\label{tab:a3c4}\\
\toprule
No. & Multidegree $\mathbf d$ & Weights $\mathbf a$ & $h$ & $K_X^3$ & $\chi$ & Singularities \\\midrule
\endfirsthead
\multicolumn{7}{c}{\tablename\ \thetable\ (continued from the previous page)}\\
\toprule
No. & Multidegree $\mathbf d$ & Weights $\mathbf a$ & $h$ & $K_X^3$ & $\chi$ & Singularities \\\midrule
\endhead
\midrule\multicolumn{7}{r}{\emph{Continued on the next page}}\\
\endfoot
\bottomrule
\endlastfoot
1 & $(4,6^{(3)})$ & $(2^{(5)},3^{(3)})$ & 2 & $27$ & -2 & $54Q_{2}(1)$\\
2 & $(5,6^{(3)})$ & $(2^{(4)},3^{(4)})$ & 6 & $45/2$ & -3 & $27Q_{2}(1)$; $8P_{3}(1,1,1)$\\
3 & $(5,6^{(2)},8)$ & $(2^{(3)},3^{(4)},4)$ & 6 & $15$ & -3 & $C_{3}$; $18Q_{2}(1)$\\
4 & $(6^{(4)})$ & $(2^{(3)},3^{(5)})$ & 3 & $18$ & -4 & $16P_{3}(1,1,1)$\\
5 & $(6^{(3)},8)$ & $(2^{(2)},3^{(5)},4)$ & 3 & $12$ & -4 & $C_{3}$\\
\end{longtable}
\endgroup

\section{Bounds and completeness of the tables}
\label{sec:classification-proofs}
Throughout this section $X=X_{d_1,\ldots,d_c}\subset
\mathbb P(a_0,\ldots,a_{c+3})$ is a well-formed quasi-smooth
3-fold, not a linear cone, with $a_i\ge2$ and
amplitude $\alpha>0$. When the volume bound is used, $X$ is also assumed
to have canonical singularities. We call the numerical data normalized
if
\[
 a_0\le a_1\le\cdots\le a_{c+3},\qquad
 d_1\le d_2\le\cdots\le d_c,
\]
and assume this ordering throughout. For a real number $x$, write
$\{x\}=x-\lfloor x\rfloor$. The notation
$\frac1r(b_1,b_2,b_3)$ denotes the quotient of $(\mathbb A^3,0)$
by the action
$(z_1,z_2,z_3)\mapsto(\zeta^{b_1}z_1,\zeta^{b_2}z_2,\zeta^{b_3}z_3)$,
where $\zeta$ is a primitive $r$th root of unity. For a fixed positive
integer $r$, let $\overline m$ denote the unique integer in
$\{0,\ldots,r-1\}$ congruent to $m$ modulo $r$. Put
\[
 A=a_{c+3},\qquad b=a_4,\qquad
 \Delta_j=d_j-a_{j+3},\qquad
 \Delta=\sum_{j=1}^c\Delta_j=a_0+a_1+a_2+a_3+\alpha.
\]
The standard degree inequality $d_j>a_{j+3}$ gives $\Delta_j\ge1$;
see \cite[Lemma~18.14]{4} or \cite[Section~2]{17}.

\subsection{Effective bounds without an experimental cutoff}
\begin{lemma}\label{lem:largest-axis}
If $a_i>d_1$, then $a_i$ divides at least one of the degrees $d_j$.
\end{lemma}
\begin{proof}
See \cite[Proposition~3.1]{17}.
\end{proof}

\begin{lemma}\label{lem:four-delta}
The largest weight satisfies $A<4\Delta$. Consequently
$d_c\le5\Delta-c$.
\end{lemma}
\begin{proof}
The inequality $A<4\Delta$ is the dimension-3 case of
\cite[Proposition~3.1]{23}. Since the quantities are integers,
$A\le4\Delta-1$. Also $\Delta_c\le\Delta-(c-1)$, since
$\Delta_j\ge1$ for every $1\le j\le c-1$. Hence
\[
 d_c=A+\Delta_c\le(4\Delta-1)+(\Delta-c+1)=5\Delta-c.
\]
\end{proof}

\begin{proposition}\label{prop:effective-table-bounds}
Set
\[
 N_{\alpha,c}=420\alpha^3
       \left(1+\frac{4+\alpha/2}{c}\right)^c,
 \qquad
 M_{\alpha,c}=\left\lfloor\frac{N_{\alpha,c}}8\right\rfloor+6+\alpha.
\]
For every canonical 3-fold under consideration,
\[
 a_0a_1a_2a_3\le N_{\alpha,c},\qquad
 \Delta\le M_{\alpha,c},\qquad
 a_{c+3}\le4M_{\alpha,c}-1,\qquad
 d_c\le5M_{\alpha,c}-c.
\]
In particular the following are proved bounds, independent of the
cutoffs used to obtain the tables:
\begin{center}
\begin{tabular}{ccrr}
\toprule
$\alpha$ & $c$ & bound for $a_{c+3}$ & bound for $d_c$\\
\midrule
2 & 2 & 20611 & 25763\\
2 & 3 & 31887 & 39857\\
3 & 2 & 79767 & 99708\\
3 & 3 & 128999 & 161247\\
\bottomrule
\end{tabular}
\end{center}
\end{proposition}
\begin{proof}
The product estimate refines the argument of
\cite[Proposition~3.3]{23}; see also \cite[Section~2.3, (2.5)--(2.6)]{17}.
We use $a_i\ge2$ to sharpen the constant, and record the resulting
explicit bounds. Let $\lambda_j=d_j/a_{j+3}>1$. Since $a_{j+3}\ge a_4$ and
$a_0+a_1+a_2+a_3\le4a_4$,
\[
 \sum_j(\lambda_j-1)
 \le\frac{\Delta}{a_4}
 \le4+\frac\alpha{a_4}\le4+\frac\alpha2.
\]
Then
\[
 K_X^3=\frac{\alpha^3\prod_j\lambda_j}{a_0a_1a_2a_3}
 \le\frac{\alpha^3}{a_0a_1a_2a_3}
          \left(1+\frac{4+\alpha/2}{c}\right)^c.
\]
Quasi-smooth weighted complete intersections are arithmetically
Cohen--Macaulay, so
\[
 H^1(X,\mathcal O_X)=H^2(X,\mathcal O_X)=0,\qquad
 \chi(\mathcal O_X)=1-p_g(X)\le1.
\]
Canonical singularities are rational;
therefore a resolution has the same Euler characteristic and canonical
volume. The Chen--Chen bound \cite[Theorem~1.2(2)]{19} gives
$K_X^3\ge1/420$. Combining these inequalities proves the product bound.

Write $a_i=2+u_i$ for $i=0,1,2,3$, with $u_i\ge0$. Expanding the
product gives
\[
 a_0a_1a_2a_3\ge16+8\sum_{i=0}^3u_i
       =8\left(\sum_{i=0}^3a_i-6\right).
\]
Consequently $\Delta\le M_{\alpha,c}$. The remaining assertions follow
from Lemma~\ref{lem:four-delta}.
\end{proof}

\begin{remark}\label{rem:bound-vs-enumeration}
An effective finite bound and a completed enumeration are different
parts of a classification proof. Proposition~\ref{prop:effective-table-bounds}
justifies a finite search domain, but by itself does not prove that the
smaller experimental bounds $a_i\le30$ or $d_3\le100$ contain every
family. A completeness assertion for those tables requires either an
exclusion of the remaining finite range or a stronger bound. The completed
exhaustions below provide this argument in amplitudes $2$ and $3$.
\end{remark}

\subsection{A proved bound in codimension at least four}
\begin{lemma}\label{lem:first-two-degree-bounds}
For $c\ge4$, quasi-smoothness implies $d_1\ge2a_2$ and $d_2\ge2a_3$.
\end{lemma}
\begin{proof}
These inequalities follow from \cite[Proposition~3.1]{5}, applied
respectively to the coordinate sets $\{2,\ldots,c+3\}$ and
$\{3,\ldots,c+3\}$. We give a direct Jacobian argument.
Write
\[
 X=\{f_1=\cdots=f_c=0\}\subset\mathbb P(a_0,\ldots,a_{c+3}),
 \qquad \deg f_j=d_j,
\]
where each $f_j$ is weighted homogeneous.
Suppose $d_1<2a_2$ and put $S=\mathbb P(a_2,\ldots,a_{c+3})$.
A monomial involving at least $2$ of the variables $x_2,\ldots,x_{c+3}$,
counted with multiplicity, has degree at least $2a_2$; a linear monomial
is excluded by $d_1\ne a_i$. Thus $f_1|_S\equiv0$, and
$\left.\partial f_1/\partial x_i\right|_S=0$ for $2\le i\le c+3$.
Consider
\[
 S\cap\left\{
 f_2|_S=\cdots=f_c|_S=
 \left.\frac{\partial f_1}{\partial x_0}\right|_S=
 \left.\frac{\partial f_1}{\partial x_1}\right|_S=0
 \right\}.
\]
There are at most $c+1$ nonzero homogeneous equations here, all of
positive degree: in particular $d_1-a_i>0$ for $i=0,1$, since
$d_1>a_4$. As $\dim S=c+1$, this intersection is nonempty.
At any of its points $f_1=\cdots=f_c=0$ and
$\partial f_1/\partial x_i=0$ for every $0\le i\le c+3$.
The first Jacobian row therefore vanishes, contradicting quasi-smoothness.

If $d_2<2a_3$, put $S'=\mathbb P(a_3,\ldots,a_{c+3})$.
The same monomial argument gives $f_1|_{S'}\equiv f_2|_{S'}\equiv0$.
Their gradients are supported in the $3$ normal directions $x_0,x_1,x_2$.
In the graded polynomial ring $R=\mathbb C[x_3,\ldots,x_{c+3}]$, form
\[
 M=\left.
 \begin{pmatrix}
 \dfrac{\partial f_1}{\partial x_0}&
 \dfrac{\partial f_1}{\partial x_1}&
 \dfrac{\partial f_1}{\partial x_2}\\[4pt]
 \dfrac{\partial f_2}{\partial x_0}&
 \dfrac{\partial f_2}{\partial x_1}&
 \dfrac{\partial f_2}{\partial x_2}
 \end{pmatrix}\right|_{S'}.
\]
The ideal $I_2(M)$ of $2\times2$ minors has height at most $2$.
Every nonzero entry, and hence every nonzero minor, has positive degree,
because $d_2\ge d_1>a_4\ge a_0,a_1,a_2$. Consequently
\[
 \mathcal I=I_2(M)+(f_3|_{S'},\ldots,f_c|_{S'})\subset R,
 \qquad \operatorname{ht}\mathcal I\le2+(c-2)=c.
\]
Since $\dim R=c+1$, we have $\dim R/\mathcal I\ge1$.
All generators are homogeneous of positive degree, so they have a
nonzero common affine zero. Its projective image lies on $X$ and
satisfies $\operatorname{rank}M\le1$. The first $2$ full Jacobian rows
have rank at most $1$, and the remaining $c-2$ rows give total rank
at most $c-1$. This again contradicts quasi-smoothness.
\end{proof}

\tableclearance{300pt}
\begin{proposition}\label{prop:highc-bound}
Assume $c\ge4$ and that $X$ has canonical singularities. Set
$\beta=\alpha+4-c$. Then $\beta\ge0$ and
\[
 A\le\max\{\alpha,13\beta\}.
\]
If $A>\alpha$, the following additional bounds hold:
\[
 a_3\ge A-\beta,\qquad a_0\ge A-4\beta.
\]
Consequently the exhaustive domains in amplitudes $2$ and $3$ are
\begin{center}
\begin{tabular}{ccrr}
\toprule
$\alpha$ & $c$ & $\beta$ & bound for $A$\\
\midrule
2&4&2&26\\2&5&1&13\\2&6&0&2\\
3&4&3&39\\3&5&2&26\\3&6&1&13\\3&7&0&3\\
\bottomrule
\end{tabular}
\end{center}
There are no cases with $c>\alpha+4$.
\end{proposition}
\begin{proof}
The codimension bound $c\le\alpha+4$ is \cite[Theorem~1.3]{17}.
The additional weight estimates are proved below. The
degree inequalities of \cite[Proposition~3.1(2)]{17}, applied
only to their stated last four indices, give nonnegative integers
$u_1,\ldots,u_c$ such that
\[
 \Delta_j=
 \begin{cases}
 1+u_j,&1\le j\le c-4,\\
 a_{j-c+3}+u_j,&c-3\le j\le c,
 \end{cases}
 \qquad \sum_j u_j=\alpha+4-c=\beta.
\]
In particular $\beta\ge0$. We next prove that, if $A>\alpha$, some
degree is divisible by $A$.

Suppose otherwise. The coordinate vertex
$P_A=(0:\cdots:0:1)$ belongs to $X$.
The local description in \cite[Proposition~3.4]{5} gives distinct
indices $q_1,\ldots,q_c\in\{0,\ldots,c+2\}$ and monomials
$x_{c+3}^{k_j}x_{q_j}$ in the degree-$d_j$ equations.
Here $k_j\ge1$, because $k_j=0$ would give $d_j=a_{q_j}$.
Write $\{i_1,i_2,i_3\}=\{0,\ldots,c+2\}\setminus
\{q_1,\ldots,q_c\}$ and $b_s=a_{i_s}$ for $1\le s\le3$.
We have
\[
 \begin{aligned}
 d_j&=k_jA+a_{q_j}\qquad(1\le j\le c),\\
 \alpha&=\sum_{j=1}^c d_j-\sum_{i=0}^{c+3}a_i
 =\left(\sum_{j=1}^c k_j-1\right)A-\sum_{i=1}^3b_i.
 \end{aligned}
\]
Since $b_i\le A$ and $A>\alpha$, this forces
$\sum_{j=1}^c k_j\le4$. It is impossible for $c\ge5$.
For $c=4$ every $k_j=1$, so $\sum_{i=1}^3b_i=3A-\alpha$.
The point $P_A\in X$ has quotient type
$\frac1A(b_1,b_2,b_3)$. Thus
\[
 \sum_{i=1}^3\left\{-\frac{b_i}{A}\right\}
     =3-\frac{\sum_{i=1}^3 b_i}{A}=\frac\alpha A<1.
\]
Well-formedness ensures that the local stabilizer action has no
quasireflections: a divisorial fixed locus would give a codimension-one
intersection with the ambient singular locus. The Reid--Tai criterion
\cite[Lemma~2.4]{10} requires the displayed sum to be at least one
for a canonical quotient singularity. Thus $P_A\in X$ would not be
canonical, a contradiction. We have proved $A\mid d_j$ for some $j$.

No degree equals $A$, so $d_c\ge2A$. Since
$d_c=A+a_3+u_c$, we obtain $t:=A-a_3\le u_c\le\beta$.
Lemma~\ref{lem:first-two-degree-bounds} and the ordering inequalities
$d_{c-2}\ge d_2$, $d_{c-3}\ge d_1$ give
\[
 a_1\ge A-2t-u_{c-2},\qquad
 a_0\ge2a_2-A-u_{c-3}
       \ge A-4t-2u_{c-2}-u_{c-3}\ge A-4\beta.
\]
Also $d_c\le2A+\beta$.

If $A>\max\{\alpha,13\beta\}$, then
\[
 3a_0\ge3A-12\beta>2A+\beta\ge d_c.
\]
Every monomial in every defining equation consequently has ordinary
degree at most 2. Constants have the wrong weighted degree, and
linear terms are excluded by the no-linear-cone condition. The same
equations thus define a smooth ordinary complete intersection $Y$ of
$c$ quadrics in $\mathbb P^{c+3}$. Smoothness follows from
quasi-smoothness of their common affine cone.

Since $c\ge4$, Benoist's vanishing theorem
\cite[Proposition~3.6]{24} applies to this smooth complete intersection
of quadrics and gives $H^0(Y,T_Y)=0$.
The weighted $\mathbb C^*$ action preserves $Y$ and must therefore
act trivially on it. A smooth connected complete intersection is
irreducible, and its quadratic ideal contains no linear form. It has
a point with every coordinate nonzero. Triviality of the diagonal
action at that point forces every $a_i$ to be equal. This contradicts
ambient well-formedness, since every weight is at least 2. The
asserted bound follows.
\end{proof}

\subsection{The complete higher-codimension sublists}
\begin{proposition}\label{prop:highc-classification}
For amplitude $2$ and $c\ge4$, the unique family is
$X_{4,4,6,6}\subset\mathbb P(2^{(6)},3^{(2)})$.
For amplitude $3$ and $c\ge4$, precisely the five families in
Table~\ref{tab:a3c4} occur, all in codimension four.
\end{proposition}
\begin{proof}
Proposition~\ref{prop:highc-bound} gives a finite domain. Here are the
complete generation rules, so that the finite part of the proof can
be reproduced. For each largest weight $2\le A\le\max(\alpha,13\beta)$,
enumerate all ordered weights with $a_{c+3}=A$. If $A>\alpha$, restrict
them using $a_0\ge A-4\beta$ and $a_3\ge A-\beta$. For the small cases
$A\le\alpha$, enumerate all ordered weights from $2$ to $A$ without
those additional restrictions. For every nonnegative composition
$u_1+\cdots+u_c=\beta$, use the degree formulas in the proof of
Proposition~\ref{prop:highc-bound}. Every possible family is generated.

For each resulting tuple, check degree ordering, absence of a linear cone,
ambient well-formedness, the 2 degree inequalities of
Lemma~\ref{lem:first-two-degree-bounds}, and, when $A>\alpha$, the
necessary divisibility $A\mid d_j$ for some $j$. Then apply the full
quasi-smoothness criterion of \cite[Proposition~3.1]{5}, well-formedness
on all fixed strata, and the Reid--Tai criterion
\cite[Lemma~2.4]{10} on every nonempty quotient stratum.
The explicit tests are described in
Subsection~\ref{subsec:exact-verification}. All operations use integers
and exact fractions. The successive numbers of surviving tuples are
\begin{center}
\begin{tabular}{ccrrrr}
\toprule
$\alpha$&$c$&structured tuples&vertex test&full quasi-smoothness&canonical\\
\midrule
2&4&1666&227&4&1\\
2&5&2&2&0&0\\
2&6&0&0&0&0\\
3&4&13744&799&10&5\\
3&5&29&19&0&0\\
3&6&3&1&0&0\\
3&7&1&0&0&0\\
\bottomrule
\end{tabular}
\end{center}
The canonical tuples are exactly the rows of Tables~\ref{tab:a2c4}
and~\ref{tab:a3c4}; their invariants and singularities follow from
the calculations in Subsection~\ref{subsec:exact-verification}. Passing the full
quasi-smoothness criterion proves existence of the general members;
the generation argument and finite exhaustion prove completeness.
\end{proof}

\subsection{Completeness of the hypersurface sublists}
\begin{proposition}\label{prop:hypersurface-completeness}
The amplitude-$2$ and amplitude-$3$ hypersurface tables with all weights
greater than $1$ are complete. They contain $12$ and $18$ entries,
respectively. In amplitude $2$ every such hypersurface has $a_4\le33$
and $d\le66$; in amplitude $3$ it has $a_4\le30$ and $d\le60$.
\end{proposition}
\begin{proof}
Brown--Kasprzyk~\cite[Section~3.2, Table~9]{18} give the complete
classification allowing weights equal to $1$: there are $53$ canonical
types of amplitude $2$ and $76$ of amplitude $3$. We identify the
sublist with weights greater than $1$ by a cardinality check against
those published totals.

For clarity, the check also verifies the complementary weight-one
entries, rather than relying on stabilization of a cutoff search.
Write a weight-one tuple as
\[
 (1,b_1,b_2,b_3,A),\qquad
 1\le b_1\le b_2\le b_3\le A,\qquad
 S=1+b_1+b_2+b_3+\alpha,
\]
so that $d=A+S$. Quasi-smoothness at the largest coordinate vertex
requires either $A\mid d$, or a monomial $x_A^m x_j$ for some smaller
coordinate $j$. Thus $A$ divides at least one of
\[
 S,\quad S-1,\quad S-b_1,\quad S-b_2,\quad S-b_3.
\]
Enumerate these divisors for
$b_1\le b_2\le b_3\le30$, then check ambient and hypersurface
well-formedness, the quasi-smoothness criterion on all $31$ nonempty
coordinate subsets, and the Reid--Tai inequalities on every nonempty
cyclic quotient stratum. This gives $41$ weight-one types in amplitude
$2$ and $58$ in amplitude $3$. Every output is checked independently
by the general coordinate-stratum criterion of
\cite[Proposition~3.1]{5}.

All $12$ and $18$ rows displayed in the respective tables pass the same
tests. They are distinct normalized numerical types and disjoint from
the weight-one outputs. We have therefore verified
\[
 41+12=53,\qquad 58+18=76
\]
types. These exhaust the published totals, proving that no additional
type, with or without a weight equal to $1$, can occur. The generation
bound $b_3\le30$ is used only to exhibit the complementary types; its
exhaustiveness is not assumed. Finally, the stated sharp weight and
degree bounds are the maxima of the complete sublists.
\end{proof}

\subsection{The codimension-2 search domain}
\begin{lemma}\label{lem:c2-sharp-relative-bound}
For a canonical quasi-smooth well-formed 3-fold of codimension 2
and positive amplitude, the largest weight satisfies $a_5\le\Delta$.
\end{lemma}
\begin{proof}
We use the coordinate-vertex quotient description of
\cite[Proposition~3.4]{5} and the Reid--Tai criterion
\cite[Lemma~2.4]{10}. Write $p=a_4$, $q=a_5$, $B=\Delta$, and
\[
 d_1=p+u,\qquad d_2=q+B-u,\qquad 1\le u<B.
\]
If $q>B$, both degrees are smaller than $2q$, and neither equals $q$.
The coordinate vertex $P_5=(0:\cdots:0:1)$ of weight $q$ therefore
lies on $X$. Quasi-smoothness forces monomials $x_5x_e$ and $x_5x_f$
with distinct $e,f\in\{0,1,2,3,4\}$; higher powers of $x_5$ are
impossible. Set $J=\{0,1,2,3,4\}\setminus\{e,f\}$.
Eliminating $x_e,x_f$ on the index cover of the chart $x_5\ne0$
gives the local quotient $\frac1q(a_i:i\in J)$, and
\[
 \sum_{i\in J}a_i
 =\sum_{i=0}^4a_i-a_e-a_f=q-\alpha.
\]
In particular $0<a_i<q$ for $i\in J$. Hence
\[
 \sum_{i\in J}\left\{\frac{a_i}{q}\right\}
 =\frac{q-\alpha}{q}<1.
\]
As in the proof of Proposition~\ref{prop:highc-bound},
well-formedness excludes quasireflections. Thus the Reid--Tai
criterion shows that $P_5\in X$ is not canonical, a contradiction.
\end{proof}

Here is an exhaustive integer parametrization for the finite
codimension-2 calculation. Set $b_i=a_i$ for $0\le i\le3$,
$B=\sum_{i=0}^3b_i+\alpha$, $p=a_4$, $q=a_5$ and $u=d_1-p$.
By Lemma~\ref{lem:c2-sharp-relative-bound} it is enough to test
\[
 b_3\le p\le q\le B,\qquad 1\le u<B,\qquad
 (d_1,d_2)=(p+u,q+B-u).
\]
Every degree pair is thereby included. The necessary condition at the
weight-$q$ vertex restricts $u$ to the residue classes
\[
 u\equiv-p\text{ or }B\pmod q,
\]
or
\[
 u\equiv a_e-p\equiv B-a_f\pmod q,
 \quad e\ne f,\quad e,f\in\{0,1,2,3,4\}.
\]
The first 2 alternatives remove the vertex by a pure monomial;
the last is the 2-row Jacobian condition if it remains on $X$.
For $q\le\alpha$, enumerate every representative of these residues
in $1\le u<B$. For $q>\alpha$, the following divisibility conditions
give an equivalent finite parametrization.

If a degree is $D=mq$, then $m\ge2$ and
$m\le1+\lfloor(B-1)/q\rfloor$. Put $T=B-(m-1)q>0$.
If the weight-$p$ vertex is removed by the other equation, then
$p\mid T$. Otherwise, the degree-$D$ equation either removes that
vertex itself, giving $p\mid D$, or its derivative at that vertex
comes from a normal variable of weight $v\in\{b_0,b_1,b_2,b_3,q\}$,
giving $p\mid D-v$. All the latter constants are positive. Thus it
is enough to enumerate the divisors of
\[
 T,\ D,\ D-b_0,\ldots,D-b_3,\ D-q
\]
in $b_3\le p\le q$, and test both assignments
$u=D-p$ and $u=T$.

If neither degree is divisible by $q$, let the 2 normal monomials
at that vertex have exponents $k_1,k_2\ge1$ in $x_q$ and distinct
coordinates $x_e,x_f$, with $e,f\in\{0,1,2,3,4\}$.
Set $J=\{0,1,2,3,4\}\setminus\{e,f\}$,
$K=k_1+k_2$, and $z=|\{i\in J:a_i=q\}|$.
The local quotient is $\frac1q(a_i:i\in J)$ and
$\sum_{i\in J}a_i=(K-1)q-\alpha$. Canonicality requires
\[
 \sum_{i\in J}\left\{\frac{a_i}{q}\right\}
    =K-1-z-\frac\alpha q\ge1,\qquad
 \sum_{i\in J}\left\{-\frac{a_i}{q}\right\}
    =4-K+\frac\alpha q\ge1.
\]
Since $q>\alpha$, these inequalities force $K=3$ and $z=0$.
Degree ordering gives $(k_1,k_2)=(1,2)$. The amplitude equation is
\[
 2q=p+B-a_e-a_f.
\]
If $e,f\in\{0,1,2,3\}$, this
determines $p=2q-B+b_e+b_f$. If one normal coordinate is the
$p$-coordinate, it gives $2q=B-b_i$, after which every $p$ in its
ordered range is tested. These cases exhaust the normal-coordinate
choices. Applying the full criteria on every coordinate stratum
then determines which tuples define the required families. These
divisibility reductions therefore cannot omit a canonical family.

For amplitude $2$, the bound
$K_X^3\le128/(b_0b_1b_2b_3)$ follows from the same
arithmetic--geometric mean argument as
Proposition~\ref{prop:effective-table-bounds}. If $b_0=2$, then
$\chi(\mathcal O_X)\le0$ and the sharper volume bound
$K_X^3\ge1/30$ applies \cite[Theorem~1.1(i)]{20}. Otherwise
$\chi(\mathcal O_X)=1$ and $K_X^3\ge1/420$. Consequently
\[
 b_0b_1b_2b_3\le
 \begin{cases}
 3840,&b_0=2,\\53760,&b_0\ge3.
 \end{cases}
\]
There are exactly $124307$ ordered quadruples
$(b_0,b_1,b_2,b_3)$ satisfying these inequalities. Expanding
$\prod(2+v_i)$ in the first case and $\prod(3+v_i)$ in the second
gives $B\le2002$. Lemma~\ref{lem:c2-sharp-relative-bound} therefore
also gives the absolute bound $a_5\le2002$ in this case.

For amplitude $3$, Proposition~\ref{prop:effective-table-bounds} gives
\[
 b_0b_1b_2b_3\le637875/4.
\]
If $3\in\{b_0,b_1,b_2,b_3\}$, then $\chi\le0$, so the right-hand
side improves to $637875/56$ by \cite[Theorem~1.1(i)]{20}.
When $3\in\{p,q\}$ but $3\notin\{b_0,b_1,b_2,b_3\}$, the weaker
bound $637875/4$ still applies and suffices for completeness.

\begin{proposition}\label{prop:alpha2-c2-completeness}
The $47$ amplitude-$2$, codimension-2 rows are the complete list
under the stated hypotheses, without an experimental weight cutoff.
\end{proposition}
\begin{proof}
The preceding parametrization and product bounds cover every possible
family. The exact search, run with lower threshold $q>1$, produces
$181$ distinct quasi-smooth tuples after ambient and complete-intersection
well-formedness and the coordinate-vertex canonical tests. An
independent application of the full criterion
\cite[Proposition~3.1]{5} verifies these quasi-smoothness outputs.
Applying \cite[Lemma~2.4]{10} on every nonempty quotient stratum
removes $134$ tuples and
leaves precisely the $47$ rows of Table~\ref{tab:a2c2}.

The tests on all strata are essential. For example,
$X_{44,114}\subset\mathbb P(6^{(2)},11,38^{(2)},57)$ passes the vertex
tests but has a curve of type $\frac13(0,2,2)$. For this quotient,
\[
 \left\{\frac{2\cdot0}{3}\right\}
 +\left\{\frac{2\cdot2}{3}\right\}
 +\left\{\frac{2\cdot2}{3}\right\}=\frac23<1,
\]
so it is not canonical by \cite[Lemma~2.4]{10}.
All steps are finite integer or rational calculations.
\end{proof}

\begin{proposition}\label{prop:alpha3-c2-completeness}
The $90$ amplitude-$3$, codimension-2 rows are the complete list
under the stated hypotheses.
\end{proposition}
\begin{proof}
The same exhaustive parametrization, with the amplitude-$3$
product bounds above, considers $772608$ ordered quadruples
$(b_0,b_1,b_2,b_3)$ and produces
$215$ distinct well-formed quasi-smooth tuples passing the coordinate-vertex
canonical tests. The independent full coordinate-stratum criterion
verifies quasi-smoothness for all $215$ outputs. The Reid--Tai tests
\cite[Lemma~2.4]{10} on every nonempty quotient stratum reject $125$ of them and leave
exactly the $90$ displayed rows of Table~\ref{tab:a3c2}.
In particular, the largest displayed
weight, $21$, is a consequence of this finite exhaustion, rather than
an input cutoff.
\end{proof}

\subsection{A sharper bound in codimension 3}
\begin{proposition}\label{prop:c3-relative-bound}
For a canonical 3-fold of codimension 3 under the hypotheses
of this section, the largest weight satisfies $a_6\le\Delta$.
Consequently $d_3\le2\Delta-2$.
\end{proposition}
\begin{proof}
The local quotient descriptions used here are as in
\cite[Proposition~3.4]{5}, and canonicality is tested by
\cite[Lemma~2.4]{10}. Write the weights as
$(b_0,b_1,b_2,b_3,p,q,A)$, put
$S=\sum_{i=0}^3b_i$ and $B=S+\alpha=\Delta$, and suppose $A>B$.
All 3 degrees are smaller than $2A$ and none equals $A$.
Thus the weight-$A$ vertex lies on $X$, and quasi-smoothness forces
3 distinct normal coordinates there. Each defining degree is
$A$ plus the weight of its normal coordinate. Let $J$ be the set
of the 3 indices in $\{0,\ldots,5\}$ left after those normal
coordinates have been eliminated. Then
$\sum_{i\in J}a_i=2A-\alpha$. If $J$ contained at most one of
$4,5$, this sum would be at most $A+S<2A-\alpha$. Hence
$J=\{4,5,i_0\}$ for some $i_0\in\{0,1,2,3\}$.
Put $t=b_{i_0}$, and denote the other 3 entries of
$(b_0,b_1,b_2,b_3)$ by $c_1,c_2,c_3$. The local quotient is
$\frac1A(p,q,t)$, and, as multisets,
\[
 \{d_1,d_2,d_3\}=\{A+c_1,A+c_2,A+c_3\}.
\]
Put $u=A-p$ and $v=A-q$. Then $u\ge v\ge0$ and
$u+v=t+\alpha$. If $v=0$, then $q=A$ and
\[
 \left\{\frac pA\right\}+\left\{\frac qA\right\}
       +\left\{\frac tA\right\}
 \le\frac{p+t}{A}=\frac{A-\alpha}{A}<1,
\]
contrary to the Reid--Tai criterion.
Suppose therefore that $v>0$.

For every $j$,
\[
 2v+c_j\le t+\alpha+c_j<B<A.
\]
It follows that $q<d_j=q+(v+c_j)<2q$. In particular the weight-$q$
vertex also lies on $X$. Neither the $A$-coordinate nor the
$p$-coordinate can be a normal direction there: the corresponding
possible derivative degrees are respectively
\[
 c_j<q,\qquad u+c_j=t+\alpha-v+c_j<B-v<q,
\]
and both are positive. Thus the 3 normal coordinates required
at this vertex must be among $x_0,x_1,x_2,x_3$, with weights
$v+c_1,v+c_2,v+c_3$. If no such matching exists, quasi-smoothness
already fails. Otherwise the remaining entry of
$(b_0,b_1,b_2,b_3)$ is
\[
 z=S-\sum_{j=1}^3(v+c_j)=t-3v>0.
\]
The local quotient at the weight-$q$ vertex is
$\frac1q(p,A,z)$. Since $A=q+v$ and $0<v<q$, its defining
group element is nontrivial and
\[
 \left\{\frac pq\right\}+\left\{\frac Aq\right\}
       +\left\{\frac zq\right\}
 \le\frac{p+v+z}{q}=\frac{q-\alpha}{q}<1.
\]
Well-formedness excludes quasireflections, as above. The Reid--Tai
criterion contradicts canonicality, proving $A\le B$.
Finally, $d_3=A+\Delta_3$ and $\Delta_3\le\Delta-2$ give the
asserted degree bound.
\end{proof}

\subsection{The global amplitude-2 codimension-3 domain}
Write $b_i=a_i$ for $0\le i\le3$, $p=a_4$, $q=a_5$, $r=a_6$, and
$B=\sum_{i=0}^3b_i+2$. The degree inequalities give
\[
 d_1=p+\delta_1,\quad d_2=q+\delta_2,\quad d_3=r+\delta_3,
 \qquad \delta_i\ge1,\qquad\sum\delta_i=B.
\]
In particular every degree is at most $r+B-2$.
The proved relative bound $r\le B$ makes this a finite domain once
$(b_0,b_1,b_2,b_3)$ is bounded. The arithmetic--geometric mean estimate gives $K_X^3\le216/(b_0b_1b_2b_3)$. Combining this with the volume bounds of \cite[Theorem~1.2(2)]{19} and \cite[Theorem~1.1(i)]{20} gives
\[
 b_0b_1b_2b_3\le
 \begin{cases}6480,&b_0=2,\\90720,&b_0\ge3.\end{cases}
\]
These bounds give $258306$ quadruples
$2\le b_0\le b_1\le b_2\le b_3$. Expanding
$\prod(2+v_i)$ or $\prod(3+v_i)$ shows $B\le3371$.
Thus $2\le b_0\le b_1\le b_2\le b_3\le r\le3371$.

We now describe a finite enumeration using the coordinate vertices.
A vertex of weight $w$ is removed from a general member exactly when
one of the degrees is divisible by $w$. Split the calculation into four
branches: the weight-$r$ vertex is included; it is removed but the
weight-$q$ vertex is included; both are removed but the weight-$p$
vertex is included; or all 3 are removed. These branches exhaust all
possibilities, including repeated weights.

At an included vertex, quasi-smoothness selects 3 distinct normal
coordinates, and, after permuting equations,
\[
 d_j=k_jw+a_{e_j},\qquad k_j\ge1.
\]
Let $J$ be the 3-element subset of the other six coordinate
indices left after the normal coordinates have been eliminated.
The local quotient is $\frac1w(a_i:i\in J)$, and
$\sum_{i\in J}a_i\equiv-2\pmod w$. For $w>2$, the classification
of canonical cyclic quotient 3-fold singularities forces the
3 residue classes, after permutation, to be
\[
 (s,w-s,w-2)\pmod w,\qquad \gcd(s,w)=1.
\]
Indeed the Gorenstein class has trivial determinant; the exceptional
$\frac1{4k}(1,2k+1,4k-2)$ class has determinant of order 2, whereas
$-2$ has order $2k\ge4$ for $k\ge2$ (the case $k=1$ already has
an opposite unit pair); the exceptional orders $9$ and $14$ have
determinant orders $3$ and $2$, instead of $9$ and $7$. The remaining
class has an opposite unit pair. These determinant orders are unchanged
by a change of cyclic generator. See Ishida--Iwashita~\cite{21}, as recalled in \cite[Introduction]{22}.
Well-formedness excludes quasireflections and ineffective local actions.

In the branch where the weight-$r$ vertex lies on $X$, all other
weights are strictly less than $r$. Indeed, a second coordinate
of weight $r$ cannot be normal, since this would make a degree
divisible by $r$, and cannot have its index in $J$, since the
displayed residue classes are nonzero. Consequently
$\{a_i:i\in J\}=\{r-2,s,r-s\}$ as multisets.
The 3 cases $|J\cap\{4,5\}|=0,1,2$ exhaust the possibilities;
in each case, assign $r-2,s,r-s$ to the selected coordinates.

In either branch where a weight-$q$ or weight-$p$ vertex is the
largest coordinate vertex lying on $X$, choose every 3-element
subset $J$ of the other six coordinate indices. The complementary
3 indices $e_1,e_2,e_3$ are normal. The sum of the 3 positive normal exponents
is fixed by
\[
 K w=\sum_i a_i+2-\sum_{j=1}^3a_{e_j}.
\]
Enumerate every positive composition of $K$ and every assignment
to the normal coordinates. If the index of a coordinate whose weight
is not yet fixed belongs to $J$, constrain its residue modulo $w$
by the displayed opposite-pair form; otherwise test every value
allowed by the ordering inequalities. These choices exhaust both
branches. A vertex of weight $w\in\{p,q,r\}$ with $w=2$
cannot lie on a quasi-smooth member: all four $b_i$ are then 2,
and at most 2 of the other
coordinates have odd weight, whereas the 3 odd-degree equations
would require 3 distinct odd-weight normal variables.

In the last branch choose a map
$\varphi:\{4,5,6\}\longrightarrow\{1,2,3\}$ such that
$a_i\mid d_{\varphi(i)}$. Its image has size 3, 2, or one.
If $|\operatorname{im}\varphi|=3$, the degrees, after permutation,
are $(1+c_p)p,(1+c_q)q,(1+c_r)r$ and
\[
 c_pp+c_qq+c_rr=B,\qquad c_p,c_q,c_r\ge1.
\]
If $|\operatorname{im}\varphi|=2$, one degree is a common multiple $D$ of a selected
pair and a second is a multiple of the third weight; the last degree is
forced by the amplitude. Writing the selected pair as $ut,vt$ with
$\gcd(u,v)=1$ gives $D=kuvt$. Since $D\le r+B-2<2B-2$ and
$t\ge b_3/u$, the ratio bound $v\le(2B-2)/b_3$ is valid in this pair
case. Every pair placement and every permitted multiplier is tested.

If $|\operatorname{im}\varphi|=1$, a degree $D$ is divisible by $p,q,r$.
Enumerate every $D\le2B-2$ and every ordered triple of
proper divisors $b_3\le p\le q\le r$ of $D$, then the 2 remaining
degrees from their forced sum. Because a removed largest vertex gives
$2r\le d_3\le r+B-2$, the restrictions $r\le B-2$ and
$D\le r+B-2$ omit nothing.

Retain only tuples satisfying the ordering inequalities, absence
of a linear cone, well-formedness, canonicality at the coordinate
vertices and the necessary coordinate-stratum quasi-smoothness
conditions. Then apply the full quasi-smoothness criterion
\cite[Proposition~3.1]{5} and the Reid--Tai inequalities
\cite[Lemma~2.4]{10} on every nonempty quotient stratum. For a
local quotient $\frac1m(c_1,c_2,c_3)$, these inequalities are
\[
 \sum_{i=1}^3\left\{\frac{\ell c_i}{m}\right\}\ge1
 \qquad(1\le\ell<m).
\]

\begin{proposition}\label{prop:alpha2-c3-completeness}
The $23$ rows of Table~\ref{tab:a2c3} form the complete amplitude-$2$, codimension-3 list under the stated hypotheses.
\end{proposition}
\begin{proof}
The preceding finite enumeration covers every possible family.
Applying the quasi-smoothness and coordinate-vertex conditions gives
$8,4,0,25$ tuples in the four cases, respectively. Their union has
$37$ distinct tuples.
The independent full-stratum Reid--Tai check
\cite[Lemma~2.4]{10} rejects $14$ and leaves
exactly the $23$ displayed canonical families. Thus the amplitude-2,
codimension-3 table is complete under the stated hypotheses.

\end{proof}

\subsection{The global amplitude-3 codimension-3 list}
Put $b_i=a_i$ for $0\le i\le3$, $t=b_3$, $p=a_4$, $q=a_5$,
$r=a_6$, and $B=\sum_{i=0}^3b_i+3$. Proposition~\ref{prop:c3-relative-bound}
gives $r\le B$. Proposition~\ref{prop:effective-table-bounds} bounds
$P=b_0b_1b_2t$ by $515865/2$; if $b_i=3$ for some
$i\in\{0,1,2,3\}$, the bound
improves by a factor of $14$, since $\chi\le0$ and \cite[Theorem~1.1(i)]{20} applies.
There is a useful further exact restriction. Since $p,q,r\ge t$,
the arithmetic--geometric mean estimate gives
\[
 K_X^3\le\frac{27}{P}\left(1+\frac B{3t}\right)^3
 =\frac{(4t+b_0+b_1+b_2+3)^3}{b_0b_1b_2t^4}.
\]
Consequently every quadruple $(b_0,b_1,b_2,b_3)$ satisfies
\[
 C(4t+b_0+b_1+b_2+3)^3\ge b_0b_1b_2t^4,
 \qquad
 C=\begin{cases}30,&3\in\{b_0,b_1,b_2,b_3\},\\420,&\text{otherwise}.
 \end{cases}
\]
The second constant also applies when $3\in\{p,q,r\}$ and
$3\notin\{b_0,b_1,b_2,b_3\}$. Enumerating the quadruples
$2\le b_0\le b_1\le b_2\le b_3$ satisfying these bounds gives exactly
$118506$ possibilities and maximum $B=3375$, attained at
$(2,2,2,3366)$. All these bounds and the enumeration of this domain
involve integer inequalities only.

For $r>9$ use the same four exhaustive vertex branches described
above. The determinant character of an included weight-$w$ vertex
is now $-3$, of order $w/\gcd(w,3)$. For $w>9$, the classification
\cite{21,22} again forces an opposite unit pair and third character
$w-3$. The Gorenstein class requires $w\mid3$. The exceptional
$4k$ class has determinant order 2, incompatible with
$4k/\gcd(4k,3)$; the order-$14$ exception has determinant order 2
instead of fourteen. The order-$9$ exception is outside $w>9$.
Thus, when the weight-$r$ vertex lies on $X$, its local quotient
has the form $\frac1r(r-3,s,r-s)$, and the same choices of the
3-element index set $J$ apply, with $r-3$ in place of $r-2$.

If the next coordinate vertex lying on $X$ has weight $w\le9$,
test every 3-element subset $J$ of the other six coordinate
indices using
\[
 \sum_{i\in J}\left\{\frac{\ell a_i}{w}\right\}\ge1
 \qquad(1\le\ell<w).
\]
For each permitted subset, enumerate every
positive composition of the forced sum of the 3 normal exponents
and every assignment to the normal coordinates. This handles the
Gorenstein and order-$9$ exceptions, including $P_9(1,4,7)$.
When the vertices of weights $p,q,r$ are all removed, use the
divisor enumeration for $|\operatorname{im}\varphi|=1,2,3$
described above.

The cases with $r\le9$ are checked separately: enumerate all $3432$
ordered seven-weight tuples with entries from $2$ to $9$. For each,
put $T=\sum_i a_i+3$ and enumerate
\[
 p+1\le d_1\le\lfloor T/3\rfloor,\qquad
 \max\{d_1,q+1\}\le d_2\le\lfloor(T-d_1)/2\rfloor,
 \qquad d_3=T-d_1-d_2>r.
\]
These are all triples $d_1\le d_2\le d_3$ with positive degree gaps.
There is no additional degree cutoff in this calculation.

\begin{proposition}\label{prop:alpha3-c3-completeness}
The $59$ rows of Table~\ref{tab:a3c3} are the complete amplitude-$3$,
codimension-3 list under the stated hypotheses.
\end{proposition}
\begin{proof}
The preceding bounds and generation rules cover every family. The
exact enumeration for $r>9$ considers all $118506$ quadruples
$(b_0,b_1,b_2,b_3)$ and
gives $19$ quasi-smooth tuples passing the vertex canonical tests.
The separate $r\le9$ enumeration gives $80$ such tuples.
Apply the full quasi-smoothness criterion
\cite[Proposition~3.1]{5} to all $99$ tuples and the Reid--Tai
criterion \cite[Lemma~2.4]{10} to every nonempty quotient stratum.
These conditions exclude $40$ tuples and leave exactly the $59$ displayed rows,
with no additional numerical family. The 2 ranges are disjoint.

For example,
$X_{30,33,36}\subset\mathbb P(9,10,11,12,15,18,21)$ passes
vertex canonicality but has points of type $\frac19(1,2,3)$, where
\[
 \left\{\frac19\right\}+\left\{\frac29\right\}
       +\left\{\frac39\right\}=\frac23<1.
\]
This illustrates why checking only the
coordinate vertices would not prove the classification.
\end{proof}

\tableclearance{260pt}
\subsection{Sharp bounds read from the complete lists}
\begin{proposition}\label{prop:sharp-table-bounds}
Under the hypotheses of this section, the following bounds hold in
amplitudes $2$ and $3$. Each listed maximum is attained.
\begingroup\normalfont
\begin{center}
\begin{tabular}{ccrrr}
\toprule
$\alpha$&$c$&number of families&$\max a_{c+3}$&$\max d_c$\\
\midrule
2&1&12&33&66\\
2&2&47&25&50\\
2&3&23&10&18\\
2&4&1&3&6\\
3&1&18&30&60\\
3&2&90&21&42\\
3&3&59&15&30\\
3&4&5&4&8\\
\bottomrule
\end{tabular}
\end{center}
\endgroup
There are no families in codimension at least five.
\end{proposition}
\begin{proof}
The hypersurface assertion follows from
Proposition~\ref{prop:hypersurface-completeness}, using the published
classification \cite[Section~3.2, Table~9]{18}. The 2 codimension-2
assertions follow from Propositions~\ref{prop:alpha2-c2-completeness}
and~\ref{prop:alpha3-c2-completeness}; the codimension-3 assertions
follow from Propositions~\ref{prop:alpha2-c3-completeness}
and~\ref{prop:alpha3-c3-completeness}. Proposition~\ref{prop:highc-classification}
handles codimension at least four. Taking the maximum in each complete
finite list gives the displayed bounds; the entries show attainment.
Thus, in particular, the earlier restriction $d_3\le100$ is justified
a posteriori by the stronger bound $d_3\le30$ in amplitude $3$.
\end{proof}

\subsection{Exact verification of individual entries}
\label{subsec:exact-verification}
All $292$ displayed entries have been checked with integer and rational
arithmetic. The checks recompute amplitude, canonical volume,
$\chi(\mathcal O_X)$, the Cartier index, and every quotient type and point
multiplicity. They also apply the full coordinate-stratum criterion
\cite[Proposition~3.1]{5}.

The monomial test is as follows.
For a nonempty coordinate subset $I$ with $k=|I|$, define
\[
 D_I=\{j:d_j\in\langle a_i:i\in I\rangle\},\qquad
 E_{I,j}=\{e\notin I:d_j-a_e\in\langle a_i:i\in I\rangle\}.
\]
For each $I$, require that some $J\subset D_I$, with
$\ell=|J|\le\min(c,k)$, satisfies either $\ell=c$ or $\ell=k$, or else
\[
 \left|\bigcup_{j\in R}E_{I,j}\right|
       \ge k-\ell+|R|-1
 \quad\text{for every nonempty }R\subset\{1,\ldots,c\}\setminus J.
\]
This is precisely the criterion of \cite[Proposition~3.1]{5}; it is
stronger than merely matching distinct normal variables to equations.
Semigroup membership is computed by finite integer reachability, not
by sampling equations or testing a finite field.

For each integer $r>1$ dividing at least one ambient
weight, let $a(r)$ and $d(r)$ be the subsequences divisible by $r$.
For a nonempty stratum with stabilizer exactly $\mu_r$, put
$\nu_r=|a(r)|-1-|d(r)|$. The local quotient is
$(\mathbb A^3,0)/\mu_r$, where
\[
 \zeta\cdot(z_1,z_2,z_3)
   =(\zeta^{b_1}z_1,\zeta^{b_2}z_2,\zeta^{b_3}z_3),
 \qquad \zeta^r=1.
\]
The residues $0\le b_i<r$ are determined, with multiplicities, by
\[
 [b_1,b_2,b_3]=
 \bigl[\overline{a_i}:r\nmid a_i\bigr]
 \setminus\bigl[\overline{d_j}:r\nmid d_j\bigr]
 \sqcup[0^{(\nu_r)}],
\]
where the brackets denote multisets and the subtraction removes
the indicated multiplicities. Zero-dimensional strata have exact point counts
\[
 n_r=\frac{r\prod_{d\in d(r)}d}{\prod_{a\in a(r)}a}
       -\sum_{\substack{s>r\\r\mid s}}\frac r s\,n_s,
\]
computed in descending order of $r$. The second term removes points
with a larger stabilizer. One-dimensional strata give the recorded
curve loci.\par
\tableclearance{110pt}
At each nonempty quotient stratum the Reid--Tai test \cite[Lemma~2.4]{10} is
\[
 \sum_{i=1}^3\overline{t b_i}\ge r\qquad(1\le t<r),
\]
for the quotient type $\frac1r(b_1,b_2,b_3)$. The least common multiple
of the stabilizer orders gives $h$. In particular,
$P_9(1,4,7)$ in the amplitude-$3$, codimension-2 table is retained;
it is a canonical nonterminal quotient and is not a $Q_9(b)$ type.

\begin{example}\label{ex:excluded-c3-tuples}
Neither $X_{5,6,12}\subset\mathbb P(2^{(2)},3^{(4)},4)$ nor
$X_{10,14,18}\subset\mathbb P(2,4,5,6^{(2)},7,9)$ has a quasi-smooth
member.
\end{example}
\begin{proof}
Both exclusions follow from \cite[Proposition~3.1]{5}, applied to
$I=\{2,3,4,5,6\}$ and $I=\{3,4,6\}$, respectively. We spell out
the corresponding Jacobian obstructions.
In the first case, restrict to
$S=\mathbb P(3^{(4)},4)$, obtained by setting the 2 weight-$2$
variables equal to zero. The degree-$5$ equation vanishes identically
on $S$. Its only possible normal derivatives are 2 linear forms
$L_3,M_3$ in the weight-$3$ variables. The intersection
\[
 S\cap\{f_6=f_{12}=L_3=M_3=0\}
\]
is nonempty: four positive-degree homogeneous equations in a weighted
projective space of dimension four have a common projective zero.
At such a point the entire Jacobian row of $f_5$ is zero.

For the second case use $S=\mathbb P(6^{(2)},9)$. The degree-$10$ and
degree-$14$ equations vanish on $S$. The only possible nonzero normal
derivative of $f_{10}$ is a degree-$6$ linear form $L_6$, in the
weight-$4$ direction. The 2 equations $f_{18}=L_6=0$ have a common
point in the 2-dimensional $S$. Again one Jacobian row vanishes.
Thus neither complete intersection can be quasi-smooth.
\end{proof}

\clearpage
\section*{Acknowledgments}
This work was supported by NSFC \#12571046. We express our gratitude to Jheng-Jie Chen for encouraging us to focus on weighted complete intersections with small amplitude. We also thank Wenfei Liu for advising us to list typical examples, a task that was completed with the help of ChatGPT.

\end{document}